\documentclass[11pt,reqno]{amsart}

\usepackage[T1]{fontenc}
\usepackage{mathtools}
\usepackage{amsmath, amsthm, amssymb}
\usepackage{hyperref}
\usepackage[margin=3cm]{geometry}
\usepackage{mathpazo}
\usepackage{tikz}
\usepackage{enumitem}
\usepackage{booktabs}
\usepackage{cleveref}
\usepackage{setspace}

\newtheorem{thm}{Theorem}[section]
\newtheorem{prop}[thm]{Proposition}
\newtheorem{lem}[thm]{Lemma}
\newtheorem{cor}[thm]{Corollary}
\theoremstyle{definition}
\newtheorem{defn}[thm]{Definition}
\newtheorem{exam}[thm]{Example}
\newtheorem{rmk}[thm]{Remark}

\numberwithin{equation}{section}

\crefname{thm}{Theorem}{Theorems}
\crefname{prop}{Proposition}{Propositions}
\crefname{lem}{Lemma}{Lemmas}
\crefname{cor}{Corollary}{Corollaries}
\crefname{defn}{Definition}{Definitions}
\crefname{exam}{Example}{Examples}
\crefname{rmk}{Remark}{Remarks}
\AddToHook{env/prop/begin}{\crefalias{thm}{prop}}
\AddToHook{env/lem/begin}{\crefalias{thm}{lem}}
\AddToHook{env/cor/begin}{\crefalias{thm}{cor}}
\AddToHook{env/defn/begin}{\crefalias{thm}{defn}}
\AddToHook{env/exam/begin}{\crefalias{thm}{exam}}
\AddToHook{env/rmk/begin}{\crefalias{thm}{rmk}}

\newcommand{\ZZ}{\mathbb{Z}}
\newcommand{\QQ}{\mathbb{Q}}
\newcommand{\KK}{\mathbb{K}}
\newcommand{\fS}{\mathfrak{S}}
\newcommand{\cA}{\mathcal{A}}
\newcommand{\cB}{\mathcal{B}}
\newcommand{\cC}{\mathcal{C}}
\newcommand{\cE}{\mathcal{E}}
\newcommand{\cF}{\mathcal{F}}
\newcommand{\cI}{\mathcal{I}}
\newcommand{\cK}{\mathcal{K}}
\newcommand{\cL}{\mathcal{L}}
\newcommand{\cP}{\mathcal{P}}
\newcommand{\cR}{\mathcal{R}}
\newcommand{\cS}{\mathcal{S}}
\newcommand{\cU}{\mathcal{U}}
\newcommand{\cW}{\mathcal{W}}
\newcommand{\cX}{\mathcal{X}}
\newcommand{\cY}{\mathcal{Y}}

\newcommand\area{\operatorname{area}}
\newcommand\dinv{\operatorname{dinv}}
\newcommand\inv{\operatorname{inv}}
\newcommand\sgn{\operatorname{sgn}}
\newcommand\wt{\operatorname{wt}}
\newcommand\pos{\operatorname{pos}}
\newcommand\arm{\operatorname{arm}}
\newcommand\leg{\operatorname{leg}}
\newcommand\gauss[2]{\genfrac{[}{]}{0pt}{}{#1}{#2}}
\newcommand\bB{\overline{B}}
\newcommand\Dyck{\mathcal{D}}
\newcommand\BN{B^{\mathrm N}}
\newcommand\qand{\quad\text{and}\quad}

\title[An area--dinv bijection]{An area--dinv bijection for the $(q,t)$-Catalan polynomial}
\author[J. Baek]{Jineon Baek}
\address{June E Huh Center for Mathematical Challenges,\newline Korea Institute for Advanced Study (KIAS), Korea}
\email{jineon.kias@gmail.com}

\author[B.-H. Hwang]{Byung-Hak Hwang}
\address{Center for AI and Natural Sciences, Korea Institute for Advanced Study (KIAS), Korea}
\email{bhwang@kias.re.kr}

\author[J. La]{Joonhyun La}
\address{School of Mathematics, Korea Institute for Advanced Study (KIAS), Korea}
\email{joonhyun@kias.re.kr}

\author[H. Yang]{Hongseok Yang}
\address{School of Computational Sciences, Korea Institute for Advanced Study (KIAS), Korea}
\email{hongseokyang@kias.re.kr}

\date{\today}

\begin{document}

\begin{abstract}
  We construct an explicit bijection on Dyck paths of semilength $n$ that
  exchanges the area and dinv statistics. This gives a bijective proof of the
  symmetry $C_n(q,t)=C_n(t,q)$ of the $(q,t)$-Catalan polynomial. The bijection
  is obtained by the Garsia--Milne involution principle from two
  sign-reversing involutions on the labelled terms of the Garsia--Haiman
  formula.
  Both follow a recursion in the size of the path, refined by the number of
  returns to the diagonal. More generally, the same construction gives a
  bijection exchanging the two statistics on Dyck paths with a set of marked
  valleys, called zero valleys.
  It also proves the Garsia--Haiman formula by sign-reversing involutions.
\end{abstract}

\maketitle
\setcounter{tocdepth}{1}
\tableofcontents

\section{Introduction}\label{sec:intro}

A Dyck path of semilength $n$ is recorded by its \emph{area word}
$\gamma=(\gamma_1,\ldots,\gamma_n)$, where $\gamma_i$ is the number of
full cells between the path and the diagonal in the row of the $i$th north
step. The area words are the nonnegative integer sequences with $\gamma_1=0$
and $\gamma_{i+1}\le\gamma_i+1$. We write $\Dyck_n$ for this set and put
$\Dyck_0=\{\varnothing\}$. Let
\[
  \area(\gamma)=\sum_{i=1}^n\gamma_i,\qquad
  \dinv(\gamma)=\#\{(i,j): i<j,\ \gamma_i-\gamma_j\in\{0,1\}\},
\]
and
\[
  C_n(q,t)=\sum_{\gamma\in\Dyck_n}q^{\area(\gamma)}t^{\dinv(\gamma)}.
\]

Garsia and Haiman~\cite{GH96} introduced the $(q,t)$-Catalan number as the
rational function
\begin{equation}\label{eq:GHintro}
  \sum_{\lambda\vdash n}
  \frac{T_\lambda^{2}\,(1-q)(1-t)\,\Pi_\lambda B_\lambda}
  {\prod_{d\in\lambda}(q^{\arm(d)}-t^{\leg(d)+1})(t^{\leg(d)}-q^{\arm(d)+1})},
\end{equation}
where $\lambda$ runs over the partitions of $n$ and the ingredients of the
summand are recalled in \Cref{sec:hooks}, and conjectured that it is a
polynomial with nonnegative integer coefficients. Haiman proved this
conjecture using the Hilbert scheme of points in the plane~\cite{Hai02}.
Haglund conjectured further that~\eqref{eq:GHintro} is the generating
function of Dyck paths by area and his bounce statistic, with $q$ marking
area and $t$ marking bounce~\cite{Hag03}, and Garsia and Haglund proved
this~\cite{GH01,GH02}. Haglund's zeta map is a bijection of $\Dyck_n$ that
sends each $\gamma$ to a path whose area is $\dinv(\gamma)$ and whose bounce
is $\area(\gamma)$. So this generating function is the same as
\[
  \sum_{\gamma\in\Dyck_n}q^{\dinv(\gamma)}t^{\area(\gamma)}=C_n(t,q),
\]
and~\eqref{eq:GHintro} is equal to
$C_n(t,q)$. Finally,
\eqref{eq:GHintro} is symmetric in $q$ and $t$, because exchanging $q$ and
$t$ in the summand of $\lambda$ gives the summand of the transposed partition
(\Cref{lem:transpose}). Therefore~\eqref{eq:GHintro} is also equal to
$C_n(q,t)$. We call this identity the \emph{Garsia--Haiman formula}.
Haglund, Morse and Zabrocki~\cite{HMZ12} conjectured a refinement of the
formula in which the Dyck paths are grouped by the points where they return
to the diagonal; it is a special case of their compositional shuffle
conjecture. Garsia, Xin and Zabrocki proved the refinement~\cite{GXZ12},
using a recursion on Dyck paths that Hicks proved bijectively~\cite{Hic12},
and this gives another proof of the Garsia--Haiman formula.

The Garsia--Haiman formula and the symmetry of~\eqref{eq:GHintro} imply
$C_n(q,t)=C_n(t,q)$. Finding a bijective proof of this symmetry,
that is, a bijection of $\Dyck_n$ exchanging $\area$ and $\dinv$, was a
long-standing open problem. Haglund states it for $\area$ and
$\mathrm{bounce}$~\cite[Open Problem~3.11]{Hag08}, which is equivalent by the
zeta map. Lee, Li and Loehr proved the symmetry combinatorially for the terms
of total degree at least $\binom n2-9$~\cite{LLL18}, and Han, Lee, Li and
Loehr extended this to $\binom n2-11$~\cite{HLLL20}. Ayyer and Sundaravaradan
gave a bijection exchanging $\area$ and $\mathrm{bounce}$ on an exponentially
large subset of the Dyck paths~\cite{AS25}. Hawkes constructed
involutions exchanging $\area$ and $\dinv$ on the paths with
$\binom n2-\area-\dinv\le\max(2n-8,\min(\area,\dinv))$~\cite{Haw26}. Very
recently, Hawkes solved the problem by constructing an involution of
$\Dyck_n$ exchanging $\area$ and $\dinv$ for every $n$~\cite{Haw26c}. For
$n\le4$, Lee, Li and Loehr proved the analogue of the
Garsia--Haiman formula for the higher $(q,t)$-Catalan polynomials and gave a
bijective proof of their symmetry~\cite{LLL14}. Related results concern
rational $(q,t)$-Catalan polynomials~\cite{KL15} and other
statistics~\cite{PPS22}. Haglund's zeta map can be computed by sorting the
steps of the path once, by their heights. Baek, Hwang, La and Yang proved
that no semilength-preserving map exchanging $\area$ and $\dinv$ can be
computed by a single sort of this kind; precisely, no such map is
weighted-rank polyregular, a class of maps on words that contains the zeta
map~\cite{BHLY26}.

We prove the following theorem, which gives another bijection of $\Dyck_n$
exchanging $\area$ and $\dinv$. Like the involution of~\cite{Haw26c}, it is
obtained by the involution principle of Garsia and
Milne~\cite{GM81pnas,GM81}. The construction of~\cite{Haw26c} works directly
with words, whereas ours passes through the summands of the Garsia--Haiman
formula.

\begin{thm}\label{thm:main}
  For every $n\ge0$ there is an explicit bijection $\Omega_n:\Dyck_n\to\Dyck_n$ such
  that for $\gamma\in\Dyck_n$,
  \[
    \area(\Omega_n(\gamma))=\dinv(\gamma)\qand\dinv(\Omega_n(\gamma))=\area(\gamma).
  \]
\end{thm}

The map $\Omega_n$ is computed by a walk, described in the outline below
(\Cref{def:Omegan}), and its inverse is computed by following the same walk
backwards (\Cref{prop:Omegan}). The walk can be long. With area words written
as strings of digits, computing $\Omega_5(00000)=01234$ takes $1{,}788$ steps
of the walk (\Cref{ex:small}). In general $\Omega_n$ is not an involution. For
example, $\Omega_5$ has the cycle
$01011\mapsto01220\mapsto01200\mapsto01112\mapsto01011$. Comparing $\area$ and $\dinv$, one obtains from $\Omega_n$
an involution exchanging the two statistics (\Cref{rmk:involution}).

The map $\Omega_n$ extends to Dyck paths decorated with nonnegative integers,
which we call \emph{path labels} and describe in the outline below
(\Cref{def:pathlabel}). The $\area$ and $\dinv$ of a path label are those of
its path plus weighted sums of these integers. The extension preserves the
sum of the integers and exchanges $\area$ and
$\dinv$ (\Cref{prop:Omegan}). With a bijection of the companion
paper~\cite{Sym}, this gives a bijection exchanging $\area$ and $\dinv$ on
the Dyck paths with zero valleys of D'Adderio, Iraci and Vanden
Wyngaerd~\cite{DIV19}, which are Dyck paths with a set of marked valleys and a
$\dinv$ that depends on the marking (\Cref{cor:valleys}). On paths without zero valleys
it is the map $\Omega_n$ of \Cref{thm:main}.

\subsection*{Outline of the construction}
We start from the two sides of the Garsia--Haiman formula. We call
$C_n(q,t)$, a sum over Dyck paths, the \emph{path side},
and~\eqref{eq:GHintro}, a sum over partitions, the \emph{hook side}. Exchanging $q$ and $t$ on the hook side is realized by a
bijection, the transposition of the partition $\lambda$, whereas on the path side it is the
symmetry for which we want a bijection. A bijective proof of the
Garsia--Haiman formula would therefore carry the transposition of $\lambda$ over to Dyck
paths. Such a proof would match each Dyck path with an object of the hook
side that contributes the same monomial in $q$ and $t$. Starting from a Dyck
path $\gamma$, pass to the hook side by the proof for $(q,t)$, transpose, and
return to a Dyck path $\gamma'$ by the proof for $(t,q)$, that is, the same
proof with $q$ and $t$ exchanged. These steps preserve the monomial. It is
$q^{\area(\gamma)}t^{\dinv(\gamma)}$ at the start and
$t^{\area(\gamma')}q^{\dinv(\gamma')}$ at the end, so $\gamma'$ has the
$\area$ and the $\dinv$ of $\gamma$ exchanged.

The Garsia--Haiman formula cannot be proved by a bijection in the usual sense, because the
summands of the hook side are rational functions. Expanding them into monomials,
with the denominators as geometric series, gives infinitely many monomials
with signs, and the monomials of $C_n(q,t)$ remain only after cancellation.
We call the objects that index the monomials of this expansion \emph{hook
labels}, and in place of a bijection we construct a signed correspondence
between hook labels and Dyck paths. Here a signed correspondence between two
\emph{signed sets}, that is, sets of labels with signs and monomial weights,
is a matching of labels of
equal weights that either cancels two labels of opposite signs in the same
set or pairs a label with one of the same sign in the other set
(\Cref{def:correspondence}); it proves combinatorially that the two sets have
the same signed generating function. The involution principle of Garsia and
Milne~\cite{GM81pnas,GM81} then gives a bijection. Starting from a Dyck path,
one applies the signed correspondences for $(q,t)$ and for $(t,q)$
alternately, moving between hook labels that cancel, until a hook label
matched with a Dyck path is reached. This is the walk that defines
$\Omega_n$.

The signed correspondence follows the algebraic proof of the Garsia--Haiman
formula in the companion paper~\cite{Sym}, which shows that the two sides
satisfy the same recursion. To keep the paper self-contained, we recall
from~\cite{Sym} the definitions and the identities that the signed
correspondences realize, with their proofs. The recursion needs two
refinements. Both sides are split according to an integer $r$, which on the
path side is the number of returns of the path to the diagonal. Both sides
also carry an auxiliary variable $x$, needed because the proof on the hook
side expands rational functions of $x$ by partial fractions; the formula is
recovered at $x=0$. On the path side $x$ enters through geometric series:
the monomial of a path is multiplied by factors of the form
$(1-xq^ht^j)^{-1}$ with $h,j\ge0$, and a
path label is a Dyck path with a nonnegative integer for each of these
factors, its \emph{counter}, which selects a term of the series
(\Cref{def:pathlabel}). The Dyck paths are the path labels whose counters
are all zero.

On the path side the recursion removes the letters $0$ of an area word,
where we call the entries $\gamma_i$ of an area word its \emph{letters}. An
area word is determined by its \emph{height data}: the numbers $\alpha_h$ of
its letters equal to $h$, and for each $h$ a binary word that records the
order in which the letters $h$ and $h+1$ occur. We call the letters equal to
$h$, with this binary word, the \emph{layer} of height $h$, which consists of
the rows of the path at distance $h$ from the diagonal. For example, the area
word $01012$ of \Cref{fig:height} has layers of heights $0$, $1$ and $2$ with
$2$, $2$ and $1$ letters. Each layer contributes separately to $\area$ and to
$\dinv$ (\Cref{lem:height}), and the path has $\alpha_0$ returns. Deleting
the layer of height $0$ and lowering
the other letters by one gives a shorter area word. This yields a recursion
that expresses the generating function $C_{m,r}(x)$ of the path labels with
$m$ letters, $r$ of which are $0$, through the functions $C_{m-r,j}(qx)$ with
$1\le j\le m-r$ (\Cref{lem:zeros}).

On the hook side we write $W_\lambda$ for the summand of the partition
$\lambda$ in~\eqref{eq:GHintro}. We picture $\lambda$ by its diagram, which
has $\lambda_i$ cells in its $i$th row, so the rows of $\lambda$ are its
parts. We multiply $W_\lambda$ by a product $1/D_\lambda(x)$ of geometric
series in $x$, one for each cell of $\lambda$, and split the result into
\emph{pieces}, one for each $r$ from $1$ to the number of rows of $\lambda$.
The split comes from expanding a polynomial attached to $\lambda$, its
boundary polynomial, in a basis of products of linear factors, called a
Newton basis (\Cref{sec:hooks}). The central result, \Cref{prop:channel}, states that the
sums $F_{m,r}(x)$ of the $r$th pieces over the partitions of $m$ satisfy the
same recursion as the $C_{m,r}(x)$. Its proof takes the terms of the
recursion that come from the partitions of $m-r$ and expands them by partial
fractions in $x$, which leads to the partitions of $m$ by adding $r$ cells in
different rows. Four further identities evaluate the resulting coefficients
(\Cref{sec:channel}).

Each of these identities is either proved by a sign-reversing involution or
is an equality between two finite products of factors $1-u$ and $(1-u)^{-1}$
with $u$ a monomial, for which we fix one rule that matches the monomials in
the expansions of the two products (\Cref{sec:signed}). In this way every
step of the proof becomes a signed correspondence, and composing them along
the recursion gives a signed correspondence between hook labels and path
labels (\Cref{prop:PQT}). We construct it for $(q,t)$ and for $(t,q)$,
identify the two sets of hook labels by transposition, and obtain $\Omega_n$
by the walk described above (\Cref{sec:bijection}). The construction depends
on choices of order, which are listed in \Cref{sec:conventions}.

The construction also proves the following identity of~\cite{Sym} by signed
correspondences.

\begin{cor}\label{cor:gh}
  For $n\ge1$, $C_n(q,t)$ is equal to~\eqref{eq:GHintro}. More generally, with
  the notation of \Cref{sec:height,sec:hooks},
  \[
    \sum_{r=1}^nC_{n,r}(q,t;x)=\sum_{\lambda\vdash n}\frac{W_\lambda}{D_\lambda(x)}.
  \]
\end{cor}

The paper is organized as follows. \Cref{sec:height} introduces height data and
the recursion on the path side. \Cref{sec:signed} collects the facts on signed
sets that we use. \Cref{sec:hooks} defines the hook labels, the boundary
polynomials and their expansion in the Newton basis. \Cref{sec:channel} proves
\Cref{prop:channel}. \Cref{sec:bijection} assembles the bijection and proves
\Cref{thm:main}, \Cref{cor:gh} and \Cref{cor:valleys}. \Cref{sec:examples} gives examples.
\section{Height data and the recursion on paths}\label{sec:height}

This section encodes an area word by its height data and derives the
recursion obtained by removing the letters $0$.

\subsection{Height data}

\begin{defn}\label{def:height}
  Let $\gamma$ be a nonempty area word with largest letter $s$. For
  $0\le h\le s$ let $\alpha_h$ be the number of letters of $\gamma$ equal to
  $h$, and put $\alpha_{s+1}=0$. Restrict $\gamma$ to its letters equal to
  $h$ or $h+1$, subtract $h$ from each of them, and delete the first letter
  (which is a $0$, see below). The resulting binary word is denoted $\pi_h$.
  The sequence $(\alpha;\pi)=((\alpha_h)_{h\le s};(\pi_h)_{h\le s})$ is the
  \emph{height data} of $\gamma$. For a binary word $\pi$, $\inv(\pi)$ is the
  number of pairs in which a $1$ precedes a $0$.
\end{defn}

\begin{lem}\label{lem:height}
  Height data define a bijection between $\Dyck_m$, $m\ge1$, and the pairs
  consisting of a composition $\alpha=(\alpha_0,\ldots,\alpha_s)$ of $m$ and
  binary words $\pi_0,\ldots,\pi_s$, where $\pi_h$
  has $\alpha_h-1$ letters $0$ and $\alpha_{h+1}$ letters $1$. Moreover
  \begin{equation}\label{eq:stats}
    \area(\gamma)=\sum_hh\,\alpha_h,\qquad
    \dinv(\gamma)=\sum_h\binom{\alpha_h}{2}+\sum_h\inv(\pi_h).
  \end{equation}
\end{lem}

\begin{proof}
  The first occurrence of a letter $h+1$ is preceded by a letter $h$, since the
  letters increase by at most one and $\gamma_1=0$. Hence every $\alpha_h$ with
  $h\le s$ is positive and the restriction of $\gamma$ to $\{h,h+1\}$ begins
  with $h$, so the height data have the stated form.

  Let $\gamma^{(h)}$ be the word obtained from $\gamma$ by deleting the letters
  larger than $h$. Let $s>0$ be the largest letter of an area word. Since the
  letters increase by at most one and the first letter is $0$, every maximal run
  of letters $s$ is immediately preceded by a letter $s-1$ and followed, if at
  all, by a letter at most $s-1$. So deleting the letters $s$ gives an area
  word. By descending induction on $h$, every $\gamma^{(h)}$ is an area
  word, and $\gamma^{(h+1)}$ is obtained from $\gamma^{(h)}$ by inserting,
  immediately after the $k$th letter $h$, the run of $1$'s that follows the
  $k$th $0$ of the word $0\pi_h$, each $1$ replaced by $h+1$. Starting from $\gamma^{(0)}=0^{\alpha_0}$, this
  recovers $\gamma$ from its height data.

  Conversely, for arbitrary data of the stated form the same insertions produce
  a word with $\gamma_1=0$ in which every inserted run of $h+1$'s follows a
  letter $h$ and is followed by a letter at most $h$. So the result is an area
  word, and its height data are the given ones. This proves the bijection.

  The formula for $\area$ is clear. A pair $i<j$ contributes to $\dinv$ if
  $\gamma_i=\gamma_j$, which gives $\sum_h\binom{\alpha_h}{2}$, or if
  $\gamma_i=\gamma_j+1=h+1$. The latter pairs are the pairs of a $1$ before a
  $0$ in $0\pi_h$, since the deleted initial $0$ is preceded by no letter, and
  they contribute $\sum_h\inv(\pi_h)$.
\end{proof}

\begin{figure}[htbp]
  \centering
  \begin{tikzpicture}[scale=0.5]
    \begin{scope}[shift={(0.0,0.0)}]
      \fill[black!15] (0,1) rectangle (1,2);
      \fill[black!15] (2,3) rectangle (3,4);
      \fill[black!15] (2,4) rectangle (3,5);
      \fill[black!15] (3,4) rectangle (4,5);
      \draw[black!25,very thin] (0,0) grid (5,5);
      \draw[black!45,dashed] (0,0) -- (5,5);
      \draw[very thick] (0,0) -- (0,1) -- (0,2) -- (2,2) -- (2,3) -- (2,4) -- (2,5) -- (5,5);
      \node[font=\scriptsize,anchor=east] at (-0.1,0.5) {$0$};
      \node[font=\scriptsize,anchor=east] at (-0.1,1.5) {$1$};
      \node[font=\scriptsize,anchor=east] at (-0.1,2.5) {$0$};
      \node[font=\scriptsize,anchor=east] at (-0.1,3.5) {$1$};
      \node[font=\scriptsize,anchor=east] at (-0.1,4.5) {$2$};
    \end{scope}
  \end{tikzpicture}
  \caption{The Dyck path with area word $01012$. The letters of the area word are written to the left of their rows, and the shaded cells give $\area=4$.}\label{fig:height}
\end{figure}
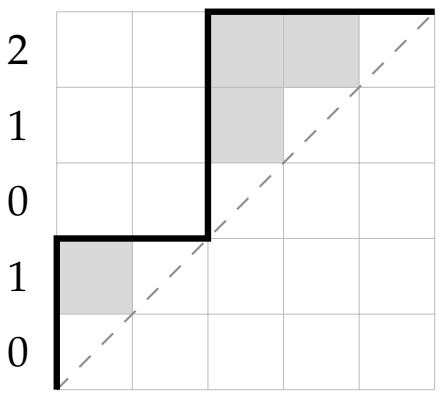

\begin{exam}\label{ex:height}
  For $\gamma=01012$ (\Cref{fig:height}) we have $\alpha=(2,2,1)$ and
  $(\pi_0,\pi_1,\pi_2)=(101,01,\varnothing)$, with inversion numbers $1,0,0$. As
  in the proof of \Cref{lem:height}, restoring the first letter gives $0101$ for
  $h=0$ and $001$ for $h=1$. Starting from $00$, insert one $1$ after each $0$
  to get $0101$, then a $2$ after the second $1$. The result is $01012$.
\end{exam}

\subsection{Path labels}\label{sec:pathlabels}
The constructions below are written in the parameters $q,t$. Each of them is
also used with $q$ and $t$ interchanged in every formula. We indicate this
version by writing $(t,q)$ in place of $(q,t)$, as in $\cC_{m,r}(t,q;x)$.
Weights are Laurent monomials in $q,t,x$. We use
\[
  (u;t)_j=\prod_{i=0}^{j-1}(1-ut^i),
\]
and the Gaussian coefficient $\gauss ab_t$, defined as the generating
function $\sum_wt^{\inv(w)}$ of binary words $w$ with $b$ letters $1$ and $a-b$
letters $0$.

\begin{defn}\label{def:pathlabel}
  Let $1\le r\le m$. A \emph{path label} of type $(m,r)$ consists of height
  data $(\alpha;\pi)$ with $\sum_h\alpha_h=m$ and $\alpha_0=r$, and a nonnegative
  integer $k_{h,j}$ for every $h\le s$ and $0\le j<\alpha_h+\alpha_{h+1}$. Its
  weight is
  \begin{equation}\label{eq:layer}
    \prod_{h=0}^{s}\Bigl[q^{h\alpha_h}\,t^{\binom{\alpha_h}{2}+\inv(\pi_h)}
    \prod_{j=0}^{\alpha_h+\alpha_{h+1}-1}\bigl(xq^ht^j\bigr)^{k_{h,j}}\Bigr].
  \end{equation}
  The set of these labels, all of sign $+$, is denoted $\cC_{m,r}=\cC_{m,r}(q,t;x)$.
  We call $xq^ht^j$ the \emph{slots} of height $h$ and $k_{h,j}$ their
  \emph{counters}.
\end{defn}

We call $m$ the \emph{size} of a path label $\theta$ of type $(m,r)$, put
$k(\theta)=\sum_{h,j}k_{h,j}$, its \emph{counter sum}, and
\[
  \area(\theta)=\sum_hh\alpha_h+\sum_{h,j}hk_{h,j},\qquad
  \dinv(\theta)=\sum_h\Bigl(\binom{\alpha_h}2+\inv(\pi_h)\Bigr)+\sum_{h,j}jk_{h,j}.
\]
By~\eqref{eq:layer} the weight of $\theta$ is
$q^{\area(\theta)}t^{\dinv(\theta)}x^{k(\theta)}$, and in the version with $q$
and $t$ interchanged it is $t^{\area(\theta)}q^{\dinv(\theta)}x^{k(\theta)}$. By \Cref{lem:height}, the labels in $\cC_{m,r}$ with counter sum $0$ are the
area words with $m$ letters and $r$ zeros, and for them $\area(\theta)$ and
$\dinv(\theta)$ are the statistics of the word. We write $C_{m,r}(x)=C_{m,r}(q,t;x)$ for the generating
function of $\cC_{m,r}$. By \Cref{lem:height} and~\eqref{eq:layer}, it is the
sum of $q^{\area(\gamma)}t^{\dinv(\gamma)}\prod_{h\ge0}(xq^h;t)_{\alpha_h+\alpha_{h+1}}^{-1}$
over the area words $\gamma$ with $m$ letters and $r$ zeros.

For $r,j\ge1$ let $\cK_{r,j}(x)$ be the set of pairs consisting of a binary
word $w$ with $r-1$ letters $0$ and $j$ letters $1$, and counters
$k_0,\ldots,k_{r+j-1}\ge0$, with weight $t^{\inv(w)}\prod_i(xt^i)^{k_i}$. Its
generating function is
\[
  K_{r,j}(x)=\frac{\gauss{r+j-1}{j}_t}{(x;t)_{r+j}}.
\]

\begin{lem}\label{lem:zeros}
  For $1\le r<m$, removing the letters of height $0$ gives a weight-preserving
  bijection
  \begin{equation}\label{eq:zeros}
    \cC_{m,r}(x)\;\longrightarrow\;
    t^{\binom r2}q^{m-r}\coprod_{j=1}^{m-r}\cK_{r,j}(x)\times\cC_{m-r,j}(qx),
  \end{equation}
  where a monomial in front of a set multiplies all weights, and in
  $\cC_{m-r,j}(qx)$ the variable $x$ is replaced by $qx$. A label in
  $\cC_{m,m}(x)$ consists of $\pi_0=0^{m-1}$ and $m$ counters, and
  $C_{m,m}(x)=t^{\binom m2}/(x;t)_m$.
\end{lem}

\begin{proof}
  Let $r<m$ and $j=\alpha_1\ge1$. The layer of height $0$ consists of $\pi_0$,
  which has $r-1$ letters $0$ and $j$ letters $1$, and the counters
  $k_{0,0},\ldots,k_{0,r+j-1}$. It is an element of $\cK_{r,j}(x)$, and its
  weight is $t^{\binom r2}$ times the weight in $\cK_{r,j}(x)$. Delete this layer
  and lower all remaining heights by one. The new composition
  $\beta_h=\alpha_{h+1}$ satisfies $\sum_hh\alpha_h=(m-r)+\sum_hh\beta_h$, each
  slot $xq^{h+1}t^i$ becomes the slot $(qx)q^ht^i$, and the binomial and
  inversion contributions do not change. This gives the weight on the right of
  \eqref{eq:zeros}. The inverse map shifts the heights of the tail up by one
  and prepends the layer. If $r=m$, then $s=0$, $\pi_0=0^{m-1}$, and there are
  $m$ slots $xt^j$.
\end{proof}

At $x=0$, \eqref{eq:zeros} is the recursion of Garsia and
Haglund~\cite{GH01} with $q$ and $t$ interchanged.
\section{Signed sets and signed correspondences}\label{sec:signed}

This section sets up signed sets and signed correspondences, factor lists for
products of binomials and geometric series, and a rule that matches the labels
of two such products with the same value.

\subsection{Signed correspondences}

\begin{defn}\label{def:signedset}
  A \emph{signed set} is a set $X$ with a map $\sgn:X\to\{\pm1\}$ and a map
  $\wt$ from $X$ to the Laurent monomials in $q,t,x$ (in
  \Cref{sec:polylabels,sec:newtonlabels} also in an auxiliary variable $y$),
  such that every fibre $\wt^{-1}(\omega)$ is finite. The \emph{signed weight}
  of $u\in X$ is $\sgn(u)\wt(u)$. For a signed set $X$, $-X$ is $X$ with all signs
  reversed, and for a monomial $\omega$, $\omega X$ is $X$ with all weights
  multiplied by $\omega$. Products of signed sets are formed with multiplied
  signs and weights, and disjoint unions keep the signs and weights of their
  elements.
\end{defn}

\begin{defn}\label{def:correspondence}
  A \emph{signed correspondence} $\phi:L\rightleftarrows R$ between signed sets
  is a fixed-point-free involution $\phi$ of $L\sqcup R$ preserving weights,
  such that $\sgn\phi(u)=-\sgn u$ if $u$ and $\phi(u)$ lie in the same set and
  $\sgn\phi(u)=\sgn u$ otherwise. Equivalently, $\phi$ is a perfect matching of
  $L\sqcup(-R)$ by pairs of opposite signs and equal weights. We say that $u$
  is \emph{paired} if $\phi(u)$ lies on the side of $u$, and that it
  \emph{crosses} otherwise.
\end{defn}

From now on, a \emph{correspondence} always means a signed correspondence.
A correspondence $L\rightleftarrows R$ read from the other side is a
correspondence $R\rightleftarrows L$. Correspondences can be multiplied by a
fixed signed set (acting trivially on the second factor) and combined over
disjoint unions.

\begin{lem}\label{lem:compose}
  Let $\phi_i:L_{i-1}\rightleftarrows L_i$, $1\le i\le k$, be signed
  correspondences. Define $\phi$ on $L_0\sqcup L_k$ as follows. Starting from
  $u$, apply the correspondence incident to the side of $u$. Whenever an element
  of an intermediate set $L_i$, $0<i<k$, is reached by $\phi_i$, apply
  $\phi_{i+1}$ to it, and whenever it is reached by $\phi_{i+1}$, apply $\phi_i$
  to it. Stop when an element of $L_0$ or $L_k$ is reached. Then this process
  always stops, and $\phi:L_0\rightleftarrows L_k$ is a signed correspondence.
\end{lem}

\begin{proof}
  Fix a monomial $\omega$. Form the graph whose vertices are the elements of
  weight $\omega$ in $L_0$, $L_k$ and two copies $L_i^{-}$, $L_i^{+}$ of each intermediate
  $L_i$, the copy $L_i^-$ being incident to $\phi_i$ and $L_i^+$ to
  $\phi_{i+1}$. Its edges are the pairs of the correspondences and the edges
  joining the two copies of each intermediate element. The graph is finite. A
  vertex in $L_0$ or $L_k$ has degree one and every other vertex has degree two,
  so the component of a vertex in $L_0\sqcup L_k$ is a path ending at another
  vertex in $L_0\sqcup L_k$, and the process above follows this path. Following the path from its
  other end gives the inverse, so $\phi$ is an involution.

  Give the copies in $L_i^-$ the opposite of the sign in $L_i$ and those in
  $L_i^+$ the sign in $L_i$, and give $L_k$ the opposite sign. Then every edge of the graph joins
  opposite signs. A path between two vertices in $L_0\sqcup L_k$ uses $j$
  correspondence edges and $j-1$ copy edges, so it has odd length and its ends
  have opposite signs in this convention. This is the sign condition of
  \Cref{def:correspondence}.
\end{proof}

We use \Cref{lem:compose} without further reference: a construction
described as a sequence of correspondences means their composite.
For correspondences $\phi_1:L_1\rightleftarrows R_1$ and
$\phi_2:L_2\rightleftarrows R_2$, the \emph{product}
$\phi_1\star\phi_2:L_1\times L_2\rightleftarrows R_1\times R_2$ is the composite
of $\phi_1\times\mathrm{id}$ and $\mathrm{id}\times\phi_2$. Explicitly, a label
of $L_1\times L_2$ is paired through its first component if $\phi_1$ pairs it,
otherwise through its second component if $\phi_2$ pairs it, and it crosses
otherwise. On $R_1\times R_2$ the second component is tested first. Products of
several factors are formed in the written order.

\begin{rmk}\label{rmk:fixed}
  Suppose that every element of $R$ has sign $+$. If $\phi:L\rightleftarrows R$ is
  a signed correspondence, no element of $R$ is paired, so $\phi$ restricts to a
  sign-reversing involution of $L$ minus $\phi(R)$, and $\phi(R)$ consists of
  elements of $L$ of sign $+$. This is the situation of the involution principle.
  If moreover every element of $L$ has sign $+$, then no element is paired, and
  $\phi$ is a weight-preserving bijection $L\to R$. In \Cref{sec:bijection} the
  map $\Omega_n$ is obtained in this way, by walking as in \Cref{lem:compose}
  between two signed correspondences from the hook labels to the path labels, one for
  $(q,t)$ and one for $(t,q)$.
\end{rmk}

\subsection{Factor labels}
We order the Laurent monomials in $q,t,x$ as follows. For $u=q^at^bx^c$ put
\[
  g(u)=(c,\,a+b,\,b)\in\ZZ^3,
\]
and call $u$ \emph{positive}, written $u\succ1$, if the first nonzero entry of
$g(u)$ is positive. Since $g$ is an injective homomorphism from the group of
monomials to $\ZZ^3$, the relation $u\succ v$ if $u/v\succ1$ is a total order
on the monomials compatible with multiplication. For every monomial $u\ne1$
exactly one of $u$ and $u^{-1}$ is positive. Every monomial
$xq^at^b$ is positive. The order is not symmetric in $q$ and $t$, since
$t\succ q$. It is used unchanged in the versions with $q$ and $t$
interchanged, where again $u\succ1$ is decided by the actual exponents of $q$,
$t$ and $x$. Hence the correspondences built below are
not obtained from each other by interchanging $q$ and $t$. Apart from
\Cref{lem:factorfinite,lem:values}, the proofs use only that $\succ$ is a total order
compatible with multiplication in which every monomial $xq^at^b$ is positive.
Another such order with finite fibres as in \Cref{lem:factorfinite} gives
another bijection. The examples in \Cref{sec:examples} use the order above.

\begin{defn}\label{def:factorlabels}
  A \emph{binomial} $1-u$ has two labels, the bit $0$ of signed weight $+1$ and
  the bit $1$ of signed weight $-u$. An \emph{inverse factor} $(1-u)^{-1}$ has
  labels $j\in\mathbb Z_{\ge0}$, called counters, of signed weight $u^j$ if $u$ is
  positive and $-u^{-j-1}$ if $u$ is not. A \emph{factor list} is a signed
  monomial (its \emph{base}) followed by a finite sequence of binomials and
  inverse factors. Its labels are the sequences of labels of its entries, with
  the product of the signed weights. Repeated entries are distinct entries.
\end{defn}

An inverse factor $(1-u)^{-1}$ is formed only for $u\ne1$. The two expansions
in \Cref{def:factorlabels} are $(1-u)^{-1}=\sum_ju^j$ and
$(1-u)^{-1}=-u^{-1}(1-u^{-1})^{-1}=-\sum_ju^{-j-1}$. The choice is made so
that increasing a counter multiplies the weight by a positive monomial. For example,
$(1-t/q)^{-1}$ has labels $(t/q)^j$, while $(1-q/t)^{-1}$ has labels
$-(t/q)^{j+1}$.

\begin{lem}\label{lem:factorfinite}
  Let $X$ be a finite disjoint union of products of finite signed sets and factor
  lists. For every monomial $\omega$, only finitely many labels of $X$ have
  weight $\omega$. In particular $X$ is a signed set.
\end{lem}

\begin{proof}
  It suffices to treat one product, and we may fix its elements of the finite
  sets and the bits of its binomials, since there are finitely many choices. The
  weight of a label is then $w_0v_1^{k_1}\cdots v_N^{k_N}$, where $w_0$ is a fixed
  monomial, $k_1,\ldots,k_N$ are the counters, and $v_i\succ1$ is $u_i$ or
  $u_i^{-1}$ for the monomial $u_i$ of the $i$th inverse factor. Write
  $g(v_i)=(v_{i1},v_{i2},v_{i3})$. Its first nonzero entry is positive, so
  $v_{i1}\ge0$. In the equation $\sum_ik_i\,g(v_i)=g(\omega)-g(w_0)$, the first
  coordinate bounds the counters $k_i$ with $v_{i1}>0$. For each choice of these,
  the second coordinate bounds the counters with $v_{i1}=0<v_{i2}$, and then the
  third coordinate bounds the remaining counters, for which $v_{i1}=v_{i2}=0$ and
  $v_{i3}>0$. So the equation has finitely many solutions.
\end{proof}

The hypothesis on the factors cannot be dropped. If $X$ and $Y$ consist of
elements of weights $q^i$ and $q^{-i}$, $i\ge0$, then $X$ and $Y$ have finite
fibres, but infinitely many pairs in $X\times Y$ have weight $1$.
All sets formed below are finite disjoint unions of products of finite signed
sets and factor lists.

The \emph{value} of a factor list is the product of its base and its entries,
a rational function of $q,t,x$. The value of a finite signed set is the sum of
its signed weights, and values of products and disjoint unions are products
and sums of values.

\begin{lem}\label{lem:values}
  Let $X$ and $Y$ be sets as in \Cref{lem:factorfinite}. If there is a signed
  correspondence $X\rightleftarrows Y$, then $X$ and $Y$ have the same value.
\end{lem}

\begin{proof}
  Substituting $q=y_1$ and $t=y_1y_2$ sends $q^at^bx^c$ to $x^cy_1^{a+b}y_2^b$,
  so $\succ$ becomes the lexicographic order of the exponents of $x$, $y_1$ and
  $y_2$. Let $\KK=\QQ((y_2))((y_1))((x))$ be the field of iterated Laurent
  series: Laurent series in $x$ whose coefficients are Laurent series in $y_1$
  with coefficients in $\QQ((y_2))$. The substitution identifies $\QQ(q,t,x)$
  with a subfield of $\KK$, and for a positive monomial $u$ the series
  $\sum_ju^j$ converges in $\KK$ to $(1-u)^{-1}$. Hence the coefficient of a
  monomial $\omega$ in the image of the value of $X$ in $\KK$ is the signed
  number of labels of $X$ of weight $\omega$, and similarly for $Y$. A signed
  correspondence preserves these numbers.
\end{proof}

\subsection{Elementary correspondences}\label{sec:elementary}

Let $u\ne1$ be a monomial. The factor list $(1-u)(1-u)^{-1}$ is
called a \emph{unit}. Its labels $(b,j)$ are in signed correspondence with the one-element set
$\{\varnothing\}$ of weight $+1$ as follows. If $u$ is positive, pair $(1,j)$
with $(0,j+1)$ and let $(0,0)$ cross to $\varnothing$. If $u$ is not positive,
pair $(0,j)$ with $(1,j+1)$ and let $(1,0)$ cross. In both cases the crossing
label has signed weight $+1$. To \emph{adjoin} a
unit means to apply this correspondence from $\{\varnothing\}$, which inserts
the crossing label. To \emph{remove} a unit means to apply it in the other direction.
When several units are adjoined or removed in one step, they are taken in the
stated order. From the side of the units, the first unit that is not at its
crossing label is paired, and the units cross only when all of them are at their
crossing labels.

A binomial $1-1$ has labels of signed weights $+1$ and
$-1$, which we pair. A product containing $1-1$ is matched entirely by
toggling the bit of the first such binomial.

The identities $1-u=-u(1-u^{-1})$ and
$(1-u)^{-1}=-u^{-1}(1-u^{-1})^{-1}$ give bijections of labels. For a binomial,
exchange the two bits and multiply the base by $-u$. For an inverse factor,
keep the counter and multiply the base by $-u^{-1}$. A factor list is
\emph{oriented} if all its monomials are positive or equal to $1$. Every factor
list can be oriented in this way.

For $d\ge1$ the identity $1-u^d=(1-u)(1+u+\cdots+u^{d-1})$ is realized by
the following correspondence, which we call a \emph{finite quotient}. The factor
$1+u+\cdots+u^{d-1}$ has the labels $j\in\{0,\ldots,d-1\}$ of weight $u^j$, so
the right side has the labels $(\epsilon,j)$, $\epsilon$ a bit of $1-u$. Send the
bits $0,1$ of $1-u^d$ to $(0,0)$ and $(1,d-1)$, and pair $(1,j)$ with $(0,j+1)$
for $0\le j<d-1$.

\subsection{Rearrangement of finite products}\label{sec:product}

\begin{lem}\label{lem:unique}
  Let $c,c'$ be signed monomials and let $e_u,e'_u$ be integers, almost all
  zero, indexed by positive monomials $u$. If
  \[
    c\prod_u(1-u)^{e_u}=c'\prod_u(1-u)^{e'_u}
  \]
  as rational functions, then $c=c'$ and $e_u=e'_u$ for all $u$.
\end{lem}

\begin{proof}
  Clearing denominators we obtain an identity between Laurent polynomials, each
  side of which is a signed monomial times a product of binomials $1-u$ with $u$
  positive. In such a product the least monomial for $\succ$ is the base, and
  all other monomials are larger. Comparing the least monomials gives $c=c'$. Cancelling, we get $\prod_u(1-u)^{f_u}=\prod_u(1-u)^{g_u}$ with
  $f_u,g_u\ge0$ and $f_ug_u=0$ for every $u$. Suppose that some $f_u$ or $g_u$ is
  positive and let $u_0$ be the least of these $u$. Expand both sides and look
  at the coefficient of the monomial $u_0$. A product of two or more terms $-u$
  is at least $u_0^2\succ u_0$, and a single term $-u$ equals $-u_0$ only if
  $u=u_0$. Hence the coefficients are $-f_{u_0}$ and
  $-g_{u_0}$, which are different. This contradiction proves $f=g=0$.
\end{proof}

\begin{defn}\label{def:productrule}
  Let $F$ and $G$ be oriented factor lists with the same value as rational
  functions. In each list, visit the binomials in list order and assign each to
  the earliest still unassigned inverse factor with the same monomial, if there
  is one. Each assigned pair is a unit. It is \emph{at its crossing label} if its
  labels are $(0,0)$. The signed correspondence $F\rightleftarrows G$ is defined on a
  label of $F$ (and symmetrically on a label of $G$) as follows.
  \begin{enumerate}[label=(\roman*)]
    \item If $F$ contains a binomial $1-1$, toggle the bit of the first one.
    \item Otherwise, if some assigned pair is not at its crossing label, apply the unit
      pairing to the first such pair (in the order of their binomials).
    \item Otherwise, let the label cross. The unassigned entries of $F$ and of $G$
      have the same monomials and types with the same multiplicities. The $k$th
      unassigned entry of $F$ with a given type and monomial is sent, with its bit
      or counter, to the $k$th such entry of $G$, and all assigned pairs of $G$ are
      put at their crossing labels.
  \end{enumerate}
\end{defn}

\begin{lem}\label{lem:productrule}
  \Cref{def:productrule} defines a signed correspondence $F\rightleftarrows G$.
\end{lem}

\begin{proof}
  If $F$ contains $1-1$, its value is $0$, so $G$ also contains $1-1$, and both
  lists are matched internally. Otherwise, the greedy assignment pairs, for
  every monomial $u$, as many binomials with inverse factors as possible, so the
  unassigned entries of $F$ form a reduced product $c_F\prod_u(1-u)^{e_u}$ equal to
  the value of $F$, and the same holds for $G$. By \Cref{lem:unique} the bases and
  the exponents agree, which justifies step (iii). In step (ii) the chosen pair
  moves from $(1,j)$ to $(0,j+1)$ or back, so it remains the first pair away from
  its crossing label and the move is a sign-reversing involution of equal weight.
  Crossing preserves sign and weight because the bases agree and pairs at their crossing labels have signed weight $1$.
\end{proof}

The assignment depends on the order of the entries when a monomial is repeated.
Whenever the rule is applied below, the order of both lists is specified. When
a unit is adjoined or removed as a separate step, it is treated by its own unit
correspondence and not by the product rule.
\section{Summands, boundary polynomials and Newton conversion}\label{sec:hooks}

This section defines the hook labels, which label the summands
$W_\lambda/D_\lambda(x)$, and splits them according to the coefficients
$P_r(\lambda)$ of a boundary polynomial in a Newton basis.

\subsection{Partition data}
We draw partitions in English notation, with rows and columns numbered from
one. For a cell $d=(i,j)$ of a partition $\lambda$, let $\arm(d)=\lambda_i-j$ and
$\leg(d)=\lambda'_j-i$ be its arm and leg, and put
\[
  w_d=q^{j-1}t^{i-1},\qquad U_d=q^{-\arm(d)}t^{\leg(d)+1},\qquad V_d=q^{\arm(d)+1}t^{-\leg(d)}.
\]
Then $U_dV_d=qt$ and $U_d,V_d\ne1$. Put $M=(1-q)(1-t)$ and
\begin{gather*}
  T_\lambda=\prod_dw_d,\qquad B_\lambda=\sum_dw_d,\qquad \bB_\lambda=\sum_dw_d^{-1},\\
  \Pi_\lambda=\prod_{d\ne(1,1)}(1-w_d),\qquad
  D_\lambda(x)=\prod_d(1-xw_d),\\
  A_\lambda=\frac{T_\lambda\Pi_\lambda}{\prod_d(1-U_d)(1-V_d)},\qquad
  W_\lambda=MB_\lambda A_\lambda,
\end{gather*}
the products and sums being over the cells of $\lambda$. In each row the arms
are the numbers $j-1$ in some order, and in each column the legs are the
numbers $i-1$. Hence $\prod_dq^{\arm(d)}t^{\leg(d)}=T_\lambda$, and
\[
  \prod_d(1-U_d)(1-V_d)=T_\lambda^{-1}\prod_d(q^{\arm(d)}-t^{\leg(d)+1})(t^{\leg(d)}-q^{\arm(d)+1}).
\]
Hence $\sum_{\lambda\vdash n}W_\lambda$ is the expression~\eqref{eq:GHintro}.

\begin{exam}\label{ex:21}
  For $\lambda=(2,1)$ the triples $(w_d,U_d,V_d)$ in row order are
  \[
    (1,t^2/q,q^2/t),\qquad(q,t,q),\qquad(t,t,q).
  \]
  Hence $T_\lambda=qt$, $B_\lambda=1+q+t$, $\Pi_\lambda=M$, and
  \[
    W_{(2,1)}=\frac{qt(1+q+t)}{(1-t^2/q)(1-q^2/t)}.
  \]
\end{exam}

\begin{defn}\label{def:hooklabel}
  The factor list of $A_\lambda$ has base $T_\lambda$ and, for the cells $(i,j)$
  in lexicographic order, the binomial $1-w_d$ (if $d\ne(1,1)$), followed by
  the inverse factors $(1-U_d)^{-1}$ and $(1-V_d)^{-1}$. Its labels form the set
  $\cA_\lambda$. The \emph{slots} of $\lambda$ are the inverse factors
  $(1-xw_d)^{-1}$ in cell order, each identified with its monomial $xw_d$ as in
  \Cref{def:pathlabel}, with label set $\cX_\lambda(x)$. The
  \emph{boundary labels} of $\lambda$ are the quadruples $(i,j;b_q,b_t)$ with
  $(i,j)\in\lambda$ and $b_q,b_t\in\{0,1\}$, of signed weight
  $(-1)^{b_q+b_t}q^{j-1+b_q}t^{i-1+b_t}$. They form a set $\cB_\lambda$ with
  generating function $MB_\lambda$. A \emph{hook label} of size $m$ is a
  partition $\lambda\vdash m$ with an element of
  $\cB_\lambda\times\cA_\lambda\times\cX_\lambda(x)$. The set of hook labels is
  \[
    \cW_m=\cW_m(q,t;x)=\coprod_{\lambda\vdash m}\cB_\lambda\times\cA_\lambda\times\cX_\lambda(x),
    \qquad\text{with generating function}\qquad
    \sum_{\lambda\vdash m}\frac{W_\lambda}{D_\lambda(x)}.
  \]
\end{defn}

\begin{lem}\label{lem:transpose}
  There is a bijection $\tau:\cW_m(q,t;x)\to\cW_m(t,q;x)$ preserving signs and
  weights, with inverse given by the same rule: replace $\lambda$ by $\lambda'$,
  carry the bit of $1-w_d$ and the slot counter of each cell $(i,j)$ to the cell
  $(j,i)$, exchange the counters of $U$ and $V$ there, and replace a boundary
  label $(i,j;b_q,b_t)$ by $(j,i;b_t,b_q)$.
\end{lem}

\begin{proof}
  With $q$ and $t$ interchanged, the cell $(j,i)$ of $\lambda'$ has
  $w=t^{i-1}q^{j-1}$, the same monomial as $w_{(i,j)}$ for $\lambda$. Arms and legs
  are exchanged by transposition, so the monomial $U$ at $(j,i)$ in the
  interchanged version is $t^{-\leg(d)}q^{\arm(d)+1}=V_d$ for $d=(i,j)$, and similarly $V$ becomes
  $U$. The boundary weights agree by the same computation, and $T_{\lambda'}$ in
  the interchanged version equals $T_\lambda$. Since orientation depends only on
  the monomials, counters are sent to counters with equal signed weights.
\end{proof}

\subsection{Boundary polynomials}
Let $\lambda\ne\varnothing$, $\ell=\ell(\lambda)$, $v_i=q^{\lambda_i}t^{i-1}$, and
\begin{gather}
  R_\lambda(y)=\prod_{i=1}^\ell(1-yv_i),\qquad
  \xi_i=t^{\ell-i},\qquad \BN_j(y)=\prod_{i=1}^j(1-y\xi_i),\notag\\
  N_\lambda(y)=(1-t/y)R_\lambda(y)-(t^\ell-t/y)R_\lambda(y/t).\label{eq:Ny}
\end{gather}

\begin{lem}\label{lem:newton}
  $N_\lambda(y)$ is a polynomial in $y$ of degree less than $\ell$ with constant term
  $MB_\lambda$. Hence there are unique $P_r(\lambda)$, $1\le r\le \ell$, with
  \begin{equation}\label{eq:newton}
    N_\lambda(y)=\sum_{r=1}^\ell P_r(\lambda)\,\BN_{\ell-r}(y),
  \end{equation}
  and $\sum_{r=1}^\ell P_r(\lambda)=MB_\lambda$. Moreover,
  \begin{equation}\label{eq:boundary}
    \sum_{r=1}^\ell\frac{P_r(\lambda)}{(y;t)_r}
    =(1-t/y)\left(\frac{D_\lambda(qy)}{D_\lambda(y)}-\frac{D_\lambda(qy/t)}{D_\lambda(y/t)}\right).
  \end{equation}
\end{lem}

\begin{proof}
  Expanding $R_\lambda$, a set $I$ of $k$ rows contributes
  \begin{equation}\label{eq:rawterm}
    \begin{aligned}
      &(-1)^k\prod_{i\in I}v_i\,\bigl[y^k-ty^{k-1}-t^{\ell-k}y^k+t^{1-k}y^{k-1}\bigr]\\
      &\qquad=(-1)^k\prod_{i\in I}v_i\,\bigl[(1-t^{\ell-k})y^k+(t^{1-k}-t)y^{k-1}\bigr]
    \end{aligned}
  \end{equation}
  to $N_\lambda$. The coefficient of $y^{-1}$ ($k=0$) and of $y^\ell$ ($k=\ell$)
  vanish. The constant term comes from $k=0,1$ and equals
  \[
    1-t^\ell-(1-t)\sum_iv_i=(1-t)\sum_{i=1}^\ell t^{i-1}(1-q^{\lambda_i})=MB_\lambda.
  \]
  The polynomials $\BN_j$, $0\le j<\ell$, have degree $j$ and nonzero leading
  coefficients, which gives existence and uniqueness of the $P_r$. Evaluating at
  $y=0$ gives $\sum_rP_r=MB_\lambda$. For~\eqref{eq:boundary}, row telescoping gives
  $D_\lambda(qy)/D_\lambda(y)=R_\lambda(y)/(y;t)_\ell$ and the same with $y/t$, and
  \[
    (1-t/y)\frac{(y;t)_\ell}{(y/t;t)_\ell}=t^\ell-t/y.
  \]
  Multiplying~\eqref{eq:boundary} by $(y;t)_\ell$ and using
  $(y;t)_\ell/(y;t)_r=\BN_{\ell-r}(y)$ turns it into~\eqref{eq:newton}.
\end{proof}

We put $P_r(\lambda)=0$ for $r>\ell(\lambda)$. We define $N_\lambda$ in this
way because~\eqref{eq:newton} at $y=tx$ gives the first strip
step~\eqref{eq:V2}.

\begin{exam}
  For $\lambda=(2,1)$, $N(y)=M(1+q+t)-Mq(q+t+qt)y$ and $\BN_1(y)=1-yt$, so
  $P_1=Mq(q+t+qt)/t$ and $P_2=M(1+q+t)-P_1=M(1+t)(1-q^2/t)$.
\end{exam}

\subsection{Polynomial labels}\label{sec:polylabels}
An \emph{unreduced label} of $\lambda$ is a pair $(I,a)$ of a set $I$ of rows,
$|I|=k$, and a branch $a\in\{0,1,2,3\}$. Its signed weight is
$(-1)^k\prod_{i\in I}v_i$ times
\[
  y^k,\qquad -ty^{k-1},\qquad -t^{\ell-k}y^k,\qquad t^{1-k}y^{k-1}
\]
for $a=0,1,2,3$ respectively. By~\eqref{eq:rawterm} the unreduced labels have
generating function $N_\lambda(y)$. The unreduced labels of degree $-1$ are
$(\varnothing,1)$ and $(\varnothing,3)$, those of degree $\ell$ are $(I,0)$ and
$(I,2)$ with $I$ the set of all rows, and those of degree $0$ are $(\varnothing,0)$, $(\varnothing,2)$,
$(\{i\},1)$, $(\{i\},3)$, of signed weights $1,-t^\ell,tv_i,-v_i$.

A \emph{reduced label} is an unreduced label of degree between $1$ and $\ell-1$, or a
boundary label of $\lambda$ (\Cref{def:hooklabel}), regarded as a label of
degree $0$.

\begin{lem}\label{lem:reduce}
  The following rules define a signed correspondence between the unreduced labels and
  the reduced labels of $\lambda$, which is the identity on labels of degree
  between $1$ and $\ell-1$.
  \begin{enumerate}[label=(\roman*)]
    \item Pair $(\varnothing,1)$ with $(\varnothing,3)$, and $(I,0)$ with $(I,2)$,
      where $I$ is the set of all rows.
    \item On boundary labels, pair $(i,j;1,b_t)$ with $(i,j+1;0,b_t)$ for
      $j<\lambda_i$, and pair $(i,1;0,1)$ with $(i+1,1;0,0)$ for $i<\ell$.
    \item Let $(1,1;0,0)$ and $(\ell,1;0,1)$ cross to $(\varnothing,0)$ and
      $(\varnothing,2)$, and let $(i,\lambda_i;1,0)$ and $(i,\lambda_i;1,1)$ cross to
      $(\{i\},3)$ and $(\{i\},1)$.
  \end{enumerate}
\end{lem}

\begin{proof}
  Every boundary label occurs exactly once in (ii) or (iii). The pairs in (i)
  and (ii) have opposite signed weights, for instance $-q^jt^{i-1+b_t}(-1)^{b_t}$
  and $q^jt^{i-1+b_t}(-1)^{b_t}$ in the first rule of (ii), and $-t^i$, $t^i$ in
  the second. The crossing labels in (iii) have signed weights $1,-t^\ell,-v_i,tv_i$,
  equal to those of their images.
\end{proof}

\subsection{Newton conversion}\label{sec:newtonlabels}
By $y\BN_j=\xi_{j+1}^{-1}(\BN_j-\BN_{j+1})$, a term $c\,y^d$ is converted to the
basis $(\BN_j)$ by $d$ successive steps starting from $j=0$. A \emph{stay}
leaves $j$ unchanged and multiplies by $\xi_{j+1}^{-1}$. An \emph{advance}
replaces $j$ by $j+1$ and multiplies by $-\xi_{j+1}^{-1}$. A \emph{conversion
word} for $y^d$ is a word of $d$ stays and advances, read from left to right.
Its \emph{final index} is its number of advances.

\begin{defn}\label{def:Plabels}
  A $P_r$-label of $\lambda$ is a reduced label $c\,y^d$ with a conversion word
  for $y^d$ of final index $\ell-r$. Its signed weight is $c$ times the
  multipliers of the steps. The set of $P_r$-labels is $\cP_r(\lambda)$, and
  $\cP_r(\lambda)=\varnothing$ for $r>\ell$.
\end{defn}

By \Cref{lem:reduce} and the uniqueness in \Cref{lem:newton}, the generating
function of $\cP_r(\lambda)$ is $P_r(\lambda)$. A boundary label has the empty conversion word and belongs
to $\cP_\ell(\lambda)$.

\begin{exam}
  For $\ell=2$, $y=t^{-1}(\BN_0-\BN_1)$. The reduced label $-q^2y$ of
  $\lambda=(2,1)$ has a stay label of weight $-q^2/t$ in $\cP_2(\lambda)$ and an
  advance label of weight $q^2/t$ in $\cP_1(\lambda)$.
\end{exam}

We need two cancellations, used in \Cref{sec:stripcorr,sec:conv}, which
express that expansion and conversion are inverse to each other.

\begin{lem}\label{lem:roundtrip}
  \begin{enumerate}[label=(\alph*)]
    \item \emph{Basis direction.} Fix $j$. Expand $\BN_j(y)$ by choosing, for
      each factor $1-y\xi_i$ in order, either $1$ (\emph{skip}) or $-y\xi_i$
      (\emph{take}), and convert the chosen power of $y$, assigning the steps to the
      taken factors in order. The labels so obtained are in signed correspondence with a one-element
      set $\{\BN_j\}$ of weight $1$ and index $j$: at the first factor that is
      not taken with an advance, toggle between skip and take with stay. The
      crossing label takes every factor with an advance.
    \item \emph{Polynomial direction.} Fix $d$. Consider conversion words $w$
      for $y^d$ together with a subset of the factors of $\BN_{e}$, $e$ the
      final index of $w$, where the $k$th advance of $w$ creates the $k$th factor.
      These labels are in signed correspondence with the one-element set $\{y^d\}$ as follows. Scan $w$ from
      the right, passing over every advance whose factor is selected. At the first
      other step, toggle a stay into an advance whose factor is not selected, or
      such an advance into a stay. The crossing label consists of advances only, with all
      factors selected.
  \end{enumerate}
  The correspondence (a) preserves the final index, and (b) preserves the
  power of $y$.
\end{lem}

\begin{proof}
  (a) Before the first factor $i$ not taken with an advance, all earlier factors
  advanced, so the current index is $i-1$ and the step at $i$ would multiply by
  $\xi_i^{-1}$. Skip contributes $1$ and take with stay contributes
  $(-\xi_i)\xi_i^{-1}=-1$. Neither changes the index, so the later steps are
  unchanged and the toggle is a sign-reversing involution preserving the first
  such factor. The crossing label contributes $\prod_i(-\xi_i)(-\xi_i^{-1})=1$ at index
  $j$.

  (b) An advance from index $j'$ whose factor is selected contributes
  $(-\xi_{j'+1}^{-1})(-y\xi_{j'+1})=y$, independently of $j'$. At the chosen step,
  from index $j'$, a stay contributes $\xi_{j'+1}^{-1}$ and an advance with
  unselected factor contributes $-\xi_{j'+1}^{-1}$. The toggle shifts the factor
  indices of the passed-over suffix by one, but each of its steps still
  contributes $y$, and the prefix is unchanged. Hence the toggle preserves the
  power of $y$ and reverses the sign, and the chosen step stays the first one
  not passed over. The crossing label contributes $y^d$.
\end{proof}

\subsection{Pieces}\label{sec:components}
For $1\le r\le m$ put
\begin{equation}\label{eq:Hmr}
  \cF_{m,r}(x)=\coprod_{\lambda\vdash m}\cP_r(\lambda)\times\cA_\lambda\times\cX_\lambda(x),
\end{equation}
with generating function
\[
  F_{m,r}(x)=\sum_{\lambda\vdash m}\frac{P_r(\lambda)A_\lambda}{D_\lambda(x)}.
\]
Only partitions with at least $r$ rows contribute. We call the $F_{m,r}(x)$ the
\emph{pieces}. Since $\sum_rP_r(\lambda)=MB_\lambda$ and
$W_\lambda=MB_\lambda A_\lambda$, their sum over $r$ is
$\sum_{\lambda\vdash m}W_\lambda/D_\lambda(x)$.

\begin{lem}\label{lem:refine}
  There is a signed correspondence $\cW_m\rightleftarrows\coprod_{r=1}^m\cF_{m,r}$.
  A label of $\cF_{m,r}$ whose reduced label is a boundary label crosses to the
  hook label with the same boundary label. A label whose conversion word is
  nonempty is paired by toggling the last step of the word.
\end{lem}

\begin{proof}
  The last step multiplies by the same $\xi_{j+1}^{-1}$ in both choices, with
  opposite signs, and it changes the final index, hence $r$, by one. The
  index stays between $0$ and $\ell-1$. Boundary labels have empty words and lie in
  $\cF_{m,\ell}$.
\end{proof}
\section{The recursion for the pieces}\label{sec:channel}

This section proves that the pieces satisfy the recursion of
\Cref{lem:zeros}, by signed correspondences.

\subsection{Statement and outline}

\begin{prop}\label{prop:channel}
  Let $1\le r<m$. There is a signed correspondence
  \begin{equation}\label{eq:channel}
    \cF_{m,r}(x)\ \rightleftarrows\
    t^{\binom r2}q^{m-r}\coprod_{j=1}^{m-r}\cK_{r,j}(x)\times\cF_{m-r,j}(qx),
  \end{equation}
  and there is a signed correspondence $\cF_{m,m}(x)\rightleftarrows\cC_{m,m}(x)$.
  In particular, by \Cref{lem:values},
  \[
    F_{m,r}(x)=t^{\binom r2}q^{m-r}\sum_{j=1}^{m-r}K_{r,j}(x)\,F_{m-r,j}(qx).
  \]
\end{prop}

In $\cF_{m-r,j}(qx)$ the slots are $(1-xqw_d)^{-1}$. For a fixed nonempty
partition $\nu$ the part of the right side of~\eqref{eq:channel} indexed by
$\nu$ has generating function $t^{\binom r2}q^{m-r}\Psi_{\nu,r}(x)$, where
\begin{equation}\label{eq:Lambda}
  \Psi_{\nu,r}(x)=\frac{A_\nu}{D_\nu(qx)}\sum_{j=1}^{\ell(\nu)}K_{r,j}(x)P_j(\nu).
\end{equation}
The proof of \Cref{prop:channel} for $r<m$ transforms $\Psi_{\nu,r}$ in five
steps, each realized by a signed correspondence. The strip expansion
(\Cref{sec:strip,sec:stripcorr}) applies partial fractions in $x$
(\Cref{sec:poles}) repeatedly and writes $\Psi_{\nu,r}$ as a combination of the
functions $1/D_{\nu+S}(x)$, with one term for each way of adding a vertical
strip $S$ of $r$ cells to $\nu$ one cell at a time. For $\nu+S=\lambda$, the
hook ratio (\Cref{sec:hookratio}) writes the coefficient of such a term as a
product over the rows of $\lambda$ that contain the cells of $S$. The sums over
permutations and subsets (\Cref{sec:subsets}) evaluate the sum of these
products as $Q_r(\lambda)$ (\Cref{sec:incoming}), and the convolutions (\Cref{sec:conv})
show that $Q_r(\lambda)=P_r(\lambda)$, the coefficient of
$A_\lambda/D_\lambda(x)$ in the sum defining $F_{m,r}(x)$. The case $r=m$ is
\Cref{lem:casem}.

The constructions use substitutions of $x$ by $qx$, $tx$ and by monomials in
$q,t$. A correspondence defined for the formal variable
$x$ is used after the substitution $x\mapsto qx$ or $x\mapsto tx$ without
change, since the substitution preserves the factor lists, and whether a
monomial of nonzero $x$-degree is positive depends only on the sign of that
degree. After a substitution $x\mapsto\zeta$ by such a monomial, every inverse factor is
$(1-u)^{-1}$ for a monomial $u\ne1$ in $q,t$, oriented by $\succ$ as in
\Cref{def:factorlabels}. A correspondence used at $x=\zeta$ is constructed there
directly, by the same rules. \Cref{tab:labels} lists the label sets used in
this section.

\begin{table}[htbp]
  \centering
  \small
  \begin{tabular}{@{}llll@{}}
    \toprule
    Set & Labels & Generating function & Defined in\\
    \midrule
    $\cC_{m,r}(x)$ & path labels of type $(m,r)$ & $C_{m,r}(x)$ & \Cref{def:pathlabel}\\
    $\cK_{r,j}(x)$ & binary words with counters & $K_{r,j}(x)$ & \Cref{sec:pathlabels}\\
    $\cA_\lambda$ & labels of the factor list of $A_\lambda$ & $A_\lambda$ & \Cref{def:hooklabel}\\
    $\cX_\lambda(x)$ & slots of $\lambda$ & $1/D_\lambda(x)$ & \Cref{def:hooklabel}\\
    $\cP_r(\lambda)$ & $P_r$-labels of $\lambda$ & $P_r(\lambda)$ & \Cref{def:Plabels}\\
    $\cF_{m,r}(x)$ & labels of the pieces & $F_{m,r}(x)$ & \Cref{sec:components}\\
    $\cR_j(x)$ & the constant and the poles & $\Theta_j(x)$ & \Cref{sec:poles}\\
    $\cI_r$ & factors $(1-t^i)^{-1}$, $1\le i<r$ & $1/(t;t)_{r-1}$ & \Cref{sec:stripcorr}\\
    $\cL(c)$ & residue labels of an ordered strip & $\prod_i\kappa_{\nu,S_{i-1}}(c_i)$ & \Cref{sec:stripcorr}\\
    $\cL'(k)$ & labels of the right side of~\eqref{eq:step6} & right side of~\eqref{eq:step6} & \Cref{prop:hookcorr}\\
    $\cY_r(\lambda)$ & labels of $Q_r(\lambda)$ & $Q_r(\lambda)$ & \Cref{sec:conv}\\
    \bottomrule
  \end{tabular}
  \caption{The label sets used in \Cref{sec:channel}.}\label{tab:labels}
\end{table}

\subsection{Partial fractions}\label{sec:poles}
Write $H_a=(1-xa)^{-1}$. In this subsection $a,b,a_i,b_i$ are Laurent
monomials in $q,t$, and $x$ is the formal variable or a monomial $\zeta$ in $q,t$. In the
latter case we assume $\zeta a\ne1$ for every $H_a$ that occurs. For formal
$x$ every monomial $xa$ is positive. For $x=\zeta$, each $\zeta a$ is a monomial in
$q,t$ different from $1$ and is oriented by its own exponents.

\begin{lem}\label{lem:difference}
  Let $a\ne b$ be monomials, and give the scalar $x(a-b)=xa(1-b/a)$ the bit of
  $1-b/a$. There is a signed correspondence
  $x(a-b)H_aH_b\rightleftarrows H_a\sqcup(-H_b)$: adjoin the unit for $xb$ to
  $H_a$ and the unit for $xa$ to $H_b$, obtaining
  $(1-xb)H_aH_b\sqcup-(1-xa)H_aH_b$. Pair the two labels with bit $0$ and equal
  counters, and identify the bit $1$ of $1-xb$ with the bit $1$ ($-xb$) of
  $x(a-b)$ and the bit $1$ of $-(1-xa)$ with the bit $0$ ($+xa$) of $x(a-b)$.
  Consequently
  \[
    x^2H_aH_b\ \rightleftarrows\ \frac{x}{a}\,(1-b/a)^{-1}\bigl(H_a\sqcup(-H_b)\bigr),
  \]
  by first adjoining the unit for $1-b/a$.
\end{lem}

\begin{proof}
  The constructions realize $H_a=(1-xb)H_aH_b$, $H_b=(1-xa)H_aH_b$ and
  $(1-xb)-(1-xa)=x(a-b)$, label by label. The second statement follows from
  $x^2=\frac xa(1-b/a)^{-1}\cdot xa(1-b/a)$.
\end{proof}

Let $(a_1,b_1),\ldots,(a_j,b_j)$ be pairs of monomials
with $a_1,\ldots,a_j$ distinct and $b_{i'}\ne a_i$ for all $i,i'$, and let
\[
  \Theta_j(x)=\prod_{i=1}^j(1-xb_i)H_{a_i}
\]
be the factor list in this order. Let $\cR_j(x)$ be the
disjoint union of a one-element set (the constant, of weight $1$) and, for
$1\le i\le j$, the factor lists
\begin{equation}\label{eq:pole}
  x(a_i-b_i)\,H_{a_i}\prod_{i'\ne i}\frac{1-b_{i'}/a_i}{1-a_{i'}/a_i},
\end{equation}
with the bit of $x(a_i-b_i)$ as in \Cref{lem:difference} and the other pairs
$i'$ in increasing order. We call the factor list~\eqref{eq:pole} the
\emph{pole} $a_i$. Partial fractions give $\Theta_j=\cR_j$.

\begin{lem}\label{lem:pole}
  There is a signed correspondence $\Theta_j(x)\rightleftarrows\cR_j(x)$, for $x$
  formal or a monomial in $q,t$. It is defined by induction on $j$, the case $j=0$ being the
  identity, as the composite of the following correspondences.
  \begin{enumerate}[label=(\roman*)]
    \item \emph{Split.} Take the product, in this order, of the correspondence
      for $j-1$ on the first $j-1$ pairs and the correspondence
      $(1-xb_j)H_{a_j}\rightleftarrows\{1\}\sqcup x(a_j-b_j)H_{a_j}$ given as follows.
      The bit $1$ of $1-xb_j$ with counter $k$ goes to the bit $-xb_j$ with counter
      $k$. If $xa_j$ is positive, the bit $0$ with counter $0$ goes to the constant
      and the bit $0$ with counter $k+1$ goes to the bit $+xa_j$ with counter $k$. If
      $xa_j$ is not positive, which happens only for $x$ a monomial in $q,t$, the bit $0$ with counter
      $k$ goes to the bit $+xa_j$
      with counter $k+1$, and the bit $+xa_j$ with counter $0$ is paired with the
      constant.
    \item \emph{Products.} In $\cR_{j-1}\times(\{1\}\sqcup x(a_j-b_j)H_{a_j})$,
      every label of a pole also records a \emph{tag}, which is either constant or an
      index $i<j$. The product of the two constants is the constant. A pole $a_i$
      times the constant keeps its labels and gets the constant tag, and so does the
      constant times the pole $a_j$. A pole $a_i$ ($i<j$) times the pole $a_j$ contains
      $x^2H_{a_i}H_{a_j}$, to which we apply \Cref{lem:difference} with
      $(a,b)=(a_i,a_j)$. This produces a pole $a_i$ and a pole $a_j$ (the latter with
      the sign $-$), carrying both coefficient bits and the inverse counter of
      $(1-a_j/a_i)^{-1}$, together with a tag recording $i$.
    \item \emph{Old poles.} At a pole $a_i$, $i<j$, the labels with the constant tag
      and with the tag $i$ form $\{1\}\sqcup x'(a_j-b_j)H'_{a_j}$ at
      $x'=a_i^{-1}$, where $H'_{a_j}=(1-a_j/a_i)^{-1}$. Apply the split (i) backwards at
      this value of $x'$. This yields the factor $(1-b_j/a_i)(1-a_j/a_i)^{-1}$
      of~\eqref{eq:pole}.
    \item \emph{New pole.} At the pole $a_j$, the labels with the constant tag and
      with the tags $i<j$ form $x(a_j-b_j)H_{a_j}$ times
      $\cR_{j-1}(\zeta)$ with $\zeta=a_j^{-1}$, because
      $-\frac1{a_i}(1-a_j/a_i)^{-1}=\frac1{a_j}(1-a_i/a_j)^{-1}$ is the value of
      $xH_{a_i}$ at $\zeta$ (by the orientation of \Cref{sec:elementary}, keeping the
      counter). Apply the correspondence for $j-1$ at $x=\zeta$
      backwards. This yields $\Theta_{j-1}(\zeta)=\prod_{i<j}(1-b_i/a_j)(1-a_i/a_j)^{-1}$.
  \end{enumerate}
\end{lem}

\begin{proof}
  Each step is a signed correspondence, by \Cref{lem:difference}, by induction
  and by the direct check of the split. The first rule keeps the factor
  $-xb_j$ and the counter of $H_{a_j}$, hence the weight. The second matches
  $(xa_j)^{k+1}=xa_j(xa_j)^k$ for positive $xa_j$, and
  $-(xa_j)^{-k-1}=xa_j\cdot(-(xa_j)^{-k-2})$ otherwise, while the pole bit
  $+xa_j$ at counter $0$ has weight $-1$. The algebra behind (ii)--(iv) is the
  usual induction for partial fractions: the coefficient of the old pole is
  multiplied by $1+\frac{a_j-b_j}{a_i-a_j}=\frac{1-b_j/a_i}{1-a_j/a_i}$, and the
  coefficient of the new pole is $(a_j-b_j)\bigl(1+\sum_{i<j}\frac{c_i}{a_j-a_i}\bigr)
  =(a_j-b_j)\Theta_{j-1}(a_j^{-1})$, where $c_i$ is the coefficient of $xH_{a_i}$ in
  $\cR_{j-1}$. The values $a_i^{-1}$ and $a_j^{-1}$ of $x$ satisfy the standing
  assumption since the $a$'s are distinct.
\end{proof}

\begin{cor}\label{cor:residue}
  With $\kappa_i=-a_i(1-b_i/a_i)\prod_{i'\ne i}(1-b_{i'}/a_i)(1-a_{i'}/a_i)^{-1}$,
  there is a signed correspondence
  \[
    x^{-1}\bigl(\{1\}\sqcup(-\Theta_j(x))\bigr)\ \rightleftarrows\ \coprod_{i=1}^j\kappa_iH_{a_i}.
  \]
  It applies \Cref{lem:pole} to $\Theta_j$, pairs the constant of $\cR_j$ with the
  element of $\{1\}$, and rewrites $-x^{-1}x(a_i-b_i)$ as the base $-a_i$ with
  the bit of $1-b_i/a_i$.
\end{cor}

A \emph{residue label} at $a_i$ consists of the bit of $1-b_i/a_i$ and the
labels of the pairs $i'\ne i$ in increasing order.

\subsection{Vertical strips}\label{sec:strip}
Fix a nonempty partition $\nu$ with $\ell=\ell(\nu)$ rows, and let
$v_i=q^{\nu_i}t^{i-1}$. A \emph{vertical strip} over $\nu$ is a set $S$ of
cells not in $\nu$, at most one in each row, such that $\nu\cup S$ is a
partition, which we write $\nu+S$. An ordering $c=(c_1,\ldots,c_r)$ of $S$ is
\emph{standard} if $\nu\cup S_i$ is a partition for each $i$, where
$S_i=\{c_1,\ldots,c_i\}$. Equivalently, standard orderings are standard Young
tableaux of the skew shape $(\nu+S)/\nu$. An \emph{ordered strip} of length $r$ over $\nu$ is
a vertical strip over $\nu$ with $r$ cells together with a standard ordering.
For a vertical strip $S$ over $\nu$, define
\[
  J_\nu(x)=\frac{D_\nu(x)D_\nu(qtx)}{D_\nu(qx)D_\nu(tx)},\qquad
  J_{\nu,S}(x)=J_\nu(x)\prod_{d\in S}\frac{1-xw_d}{1-xtw_d}.
\]

\begin{lem}\label{lem:vertical}
  For $r\ge2$ and $j\ge1$,
  \begin{align}
    K_{r,j}(x)&=\frac{K_{r-1,j}(x)-K_{r-1,j}(tx)}{x(1-t^{r-1})},\label{eq:V1}\\
    \Psi_{\nu,1}(x)&=\frac{A_\nu}{D_\nu(x)}\cdot\frac{1-J_\nu(x)}{x},\label{eq:V2}\\
    (1-t^{r-1})\Psi_{\nu,r}(x)&=\frac1x\Bigl(\Psi_{\nu,r-1}(x)-\frac{D_\nu(qtx)}{D_\nu(qx)}\Psi_{\nu,r-1}(tx)\Bigr),\label{eq:V3}\\
    J_{\nu,S}(x)&=\frac{D_{\nu+S}(x)D_\nu(qtx)}{D_\nu(qx)D_{\nu+S}(tx)},\label{eq:V4}\\
    J_\nu(x)&=\frac{1-x}{1-xt^\ell}\prod_{i=1}^\ell\frac{1-xtv_i}{1-xv_i}.\label{eq:V5}
  \end{align}
\end{lem}

\begin{proof}
  Put $n_1=r+j-1$. The denominators of $K_{r-1,j}(x)$ and $K_{r-1,j}(tx)$ are
  $(x;t)_{n_1}$ and $(tx;t)_{n_1}$, so the right side of~\eqref{eq:V1} equals
  $(1-t^{n_1})\gauss{n_1-1}{j}_t/\bigl((1-t^{r-1})(x;t)_{n_1+1}\bigr)$. Thus
  \eqref{eq:V1} is equivalent to
  \begin{equation}\label{eq:gaussdelete}
    (1-t^{r-1})\gauss{n_1}{j}_t=(1-t^{n_1})\gauss{n_1-1}{j}_t.
  \end{equation}
  Consider words of length $n_1$ with $j$ letters $1$ and one distinguished
  letter $0$, its index among the letters $0$ being $g\in\{0,\ldots,r-2\}$ and its
  position in the word being $i\in\{0,\ldots,n_1-1\}$ (both counted from zero).
  Deleting it removes $i-g$ inversions, so $t^{\inv(w)+g}=t^{\inv(w')+i}$ for the
  word $w'$ obtained. Summing over all such words and multiplying by $1-t$
  gives~\eqref{eq:gaussdelete}.

  For~\eqref{eq:V2}, $\gauss jj_t=1$ and, by~\eqref{eq:newton} at $y=tx$,
  \[
    \sum_jK_{1,j}(x)P_j(\nu)=\frac1{1-x}\sum_j\frac{P_j(\nu)}{(tx;t)_j}
    =\frac{N_\nu(tx)}{(x;t)_{\ell+1}},
  \]
  where $N_\nu(tx)=(1-x^{-1})R_\nu(tx)-(t^\ell-x^{-1})R_\nu(x)$.
  Writing $1-x^{-1}=-x^{-1}(1-x)$ and $x^{-1}-t^\ell=x^{-1}(1-xt^\ell)$, and using
  $R_\nu(x)/(x;t)_\ell=D_\nu(qx)/D_\nu(x)$ and the same identity at $tx$, we obtain
  \begin{equation}\label{eq:v2labels}
    \frac{N_\nu(tx)}{D_\nu(qx)(x;t)_{\ell+1}}=\frac{1-J_\nu(x)}{x\,D_\nu(x)},
  \end{equation}
  which is~\eqref{eq:V2}. Multiplying~\eqref{eq:V1} by $A_\nu P_j(\nu)/D_\nu(qx)$
  and summing over $j$ gives~\eqref{eq:V3}, since
  \[
    \frac{A_\nu}{D_\nu(qx)}\sum_jK_{r-1,j}(tx)P_j(\nu)=\frac{D_\nu(qtx)}{D_\nu(qx)}\Psi_{\nu,r-1}(tx).
  \]
  Finally,~\eqref{eq:V4} follows from
  $D_{\nu+S}(x)=D_\nu(x)\prod_{d\in S}(1-xw_d)$, and~\eqref{eq:V5} from the
  telescoping product
  \[
    \frac{D_\nu(qx)}{D_\nu(x)}=\prod_{i=1}^\ell\frac{1-xv_i}{1-xt^{i-1}}
  \]
  and its value at $tx$.
\end{proof}

\begin{lem}\label{lem:addable}
  Let $S$ be a vertical strip over $\nu$ containing $k_0$ cells in new rows (rows
  below $\ell$). In~\eqref{eq:V4}--\eqref{eq:V5}, cancel the factor of every row
  $i$ that contains a cell of $S$ against the factor $(1-xw_d)/(1-xtw_d)$ of that
  cell. In each maximal block of rows $f_0,\ldots,e$ of equal length in $\nu$,
  cancel the numerator of each row against the denominator of the next row of
  the block. Then
  \[
    J_{\nu,S}(x)=\prod_{i=1}^{j}\frac{1-xb_i}{1-xa_i},
  \]
  where the pairs $(a_i,b_i)$ are, for every block whose rows are not all in
  $S$, ordered by the top row of the block,
  \[
    a_i=q^{\nu_f}t^{f-1},\qquad b_i=q^{\nu_f}t^{e}\qquad(f=\text{first row of the
    block not in }S,\ e=\text{last row of the block}),
  \]
  followed by the \emph{new-row pair} $(a_j,b_j)=(t^{\ell+k_0},1)$. The $a_i$ are the
  weights of the cells that \emph{extend} $S$, that is, the cells $c\notin S$ such
  that $S\cup\{c\}$ is a vertical strip over $\nu$.
  They are distinct, and $b_{i'}\ne a_i$ for all $i,i'$.
\end{lem}

\begin{proof}
  In a block of equal rows the rows of $S$ form an initial segment, since
  otherwise $\nu+S$ is not a partition. The factor $(1-xw_d)/(1-xtw_d)$ of a cell
  $d=(i,\nu_i+1)$ of $S$ is the inverse of the factor of row $i$ in~\eqref{eq:V5}.
  The remaining rows of a block have $v_{i+1}=tv_i$, so their factors telescope
  to $(1-xtv_e)/(1-xv_f)$. The new-row cells have weights
  $t^\ell,\ldots,t^{\ell+k_0-1}$ and replace $1-xt^\ell$ by $1-xt^{\ell+k_0}$. A cell can be
  added to $\nu+S$ keeping a vertical strip exactly when it lies at the end of
  the first row not in $S$ of a block not contained in $S$, or in the first new
  row. Different blocks
  have different powers of $q$ in $a_i$ and $b_i$, the new-row pair has $q$-degree
  $0$ while the others have positive $q$-degree, and within a block the
  $t$-degree of $b_i$ exceeds that of $a_i$.
\end{proof}

For a rational function $f$ of $x$ with at most a simple pole at $x=u^{-1}$,
and for a cell $c$ that extends $S$, put
\[
  \rho_u(f)=\bigl((1-ux)f(x)\bigr)\big|_{x=u^{-1}},\qquad
  \kappa_{\nu,S}(c)=\rho_c\Bigl(\frac{1-J_{\nu,S}}{x}\Bigr)=-c\,\rho_c(J_{\nu,S}),
\]
identifying a cell with its weight. By \Cref{cor:residue} and
\Cref{lem:addable}, $\kappa_{\nu,S}(a_i)=\kappa_i$ and
\[
  \frac{1-J_{\nu,S}(x)}{x}=\sum_c\frac{\kappa_{\nu,S}(c)}{1-xc}.
\]

\begin{exam}
  For $\nu=(1)$ and $S=\varnothing$ the pairs are $(q,qt)$ and $(t,1)$, and
  $\kappa_{\nu,\varnothing}(q)=-q(1-t)\frac{1-q^{-1}}{1-t/q}=\frac{Mq}{q-t}$. For
  $\nu=(2,2,1)$ and $S=\{(1,3)\}$ the pairs are $(q^2t,q^2t^2)$, $(qt^2,qt^3)$,
  $(t^3,1)$, adding a cell to rows $2,3,4$.
\end{exam}

\begin{prop}\label{prop:stripexp}
  For $r\ge1$,
  \[
    \Psi_{\nu,r}(x)=\sum_{c}\frac{A_\nu}{(t;t)_{r-1}}
    \prod_{i=1}^r\kappa_{\nu,S_{i-1}}(c_i)\,\frac{1}{D_{\nu+S}(x)},
  \]
  the sum over the ordered strips $c=(c_1,\ldots,c_r)$ over $\nu$, with vertical
  strip $S$.
\end{prop}

\begin{proof}
  For $r=1$ this is~\eqref{eq:V2} with the residue expansion of
  $(1-J_\nu)/x$, since $A_\nu D_\nu(x)^{-1}(1-xc)^{-1}=A_\nu D_{\nu+c}(x)^{-1}$. For
  $r\ge2$, insert the formula for $\Psi_{\nu,r-1}$ into~\eqref{eq:V3}. The term of
  an ordered strip of length $r-1$, with vertical strip $S$, becomes
  $D_{\nu+S}(x)^{-1}(1-J_{\nu,S}(x))/x$ by~\eqref{eq:V4}, and the residue
  expansion of $(1-J_{\nu,S})/x$ adds a last cell.
\end{proof}

\subsection{The strip correspondence}\label{sec:stripcorr}
We realize \Cref{prop:stripexp} by a signed correspondence. Let $\cI_r$ be
the labels of the inverse factors $(1-t^i)^{-1}$, $1\le i<r$, in increasing
order. For an ordered strip $c$, let $\cL(c)$ be the product of the residue
labels of $\kappa_{\nu,S_{i-1}}(c_i)$ for $i=1,\ldots,r$, in this
order.

\begin{prop}\label{prop:stripcorr}
  For $r\ge1$ there is a signed correspondence
  \[
    \coprod_{j}\cK_{r,j}(x)\times\cP_j(\nu)\times\cA_\nu\times\cX_\nu(qx)
    \ \rightleftarrows\
    \coprod_{c}\cA_\nu\times\cI_r\times\cL(c)\times\cX_{\nu+S}(x),
  \]
  the union on the right over ordered strips $c$ of length $r$ over $\nu$, with
  vertical strip $S$, where the slot of each new cell $c_i$ is placed at $c_i$ in
  the cell order of $\nu+S$.
\end{prop}

The labels of $\cA_\nu$ are carried unchanged throughout. The construction is
by induction on $r$.

For $r=1$, put $\ell=\ell(\nu)$ and $y=tx$. A label of
$\cK_{1,j}(x)$ is the word $1^j$ with counters for the slots
$x,xt,\ldots,xt^j$.
\begin{enumerate}[label=(\alph*)]
  \item Adjoin, for $i=1,\ldots,\ell-j$ in this order, the unit for $1-yt^{\ell-i}$.
    The new inverse factors complete the slots to $x,xt,\ldots,xt^\ell$, which we
    call the \emph{exterior slots} and identify by their monomials. The new
    binomials are the factors of $\BN_{\ell-j}(y)$. In this form the value is
    $P_j(\nu)\BN_{\ell-j}(tx)A_\nu/\bigl((x;t)_{\ell+1}D_\nu(qx)\bigr)$.
  \item Apply the polynomial-direction round trip (\Cref{lem:roundtrip}(b))
    backwards to the conversion word of the $P_j$-label and the chosen bits of
    $\BN_{\ell-j}(y)$, and then the reduction (\Cref{lem:reduce}) backwards. We obtain
    an unreduced label of $N_\nu(y)$, $y=tx$, together with the exterior slots, $\cA_\nu$
    and $\cX_\nu(qx)$. This is the left side of~\eqref{eq:v2labels}.
  \item Branches $0,1$ are the bits of $1-t/y=1-x^{-1}$ times a label of
    $R_\nu(tx)$. Orient this binomial as $-x^{-1}(1-x)$ and remove the unit formed
    by $1-x$ and the exterior slot $x$. Branches $3,2$ are the bits $0,1$ of
    $x^{-1}(1-xt^\ell)$ times a label of $R_\nu(x)$. Remove the unit formed by
    $1-xt^\ell$ and the exterior slot $xt^\ell$, and then, for $i=1,\ldots,\ell$, the unit
    formed by the factor $1-xv_i$ of $R_\nu(x)$ and the slot $(1-xq^{\nu_i}t^{i-1})^{-1}$
    of the last cell of row $i$ in $\cX_\nu(qx)$. Thus branches $0,1$ have value
    $-x^{-1}R_\nu(tx)A_\nu/\bigl((tx;t)_\ell D_\nu(qx)\bigr)$, and branches $3,2$
    have value $x^{-1}A_\nu/\bigl((x;t)_\ell\prod_d(1-xqw_d)\bigr)$, the product
    over the cells $d$ of $\nu$ that are not the last cell of their row.
  \item Rename slots: the exterior slot $xt^{i-1}$ becomes the slot of the cell
    $(i,1)$ of $\nu$, and the slot of a cell $(i,k)$, $k<\nu_i$, in $\cX_\nu(qx)$
    becomes the slot of $(i,k+1)$ in $\cX_\nu(x)$. On branches $3,2$ this gives the
    constant branch $x^{-1}\cX_\nu(x)$. On branches $0,1$ the cell $(1,1)$ has no
    slot yet: adjoin the unit for $1-x$ there. The remaining factors, namely this
    $1-x$, the exterior slot $xt^\ell$, the factors $1-xtv_i$ of $R_\nu(tx)$ and the
    slots of the last cells $(1-xv_i)^{-1}$, form $J_\nu(x)$ in the form
    \eqref{eq:V5}, and the branch is $-x^{-1}\cX_\nu(x)\times J_\nu(x)$.
  \item In each block of equal rows remove the unit formed by the numerator of
    a row and the denominator of the next row, in row order, and arrange the
    remaining factors in the order of the pairs (old blocks by their top row, the new-row pair
    $(1-x)(1-xt^\ell)^{-1}$ last). This is $J_\nu$ in the form of \Cref{lem:addable}
    with $S=\varnothing$. Apply \Cref{cor:residue} to
    $x^{-1}(\{1\}\sqcup -J_\nu)$. The inverse factor $H_{a_i}=(1-xw_c)^{-1}$ of a
    residue becomes the slot of the new cell $c$.
\end{enumerate}

For $r\ge2$, put $n_1=r+j-1$.
\begin{enumerate}[label=(\alph*)]
  \item Adjoin the unit for $1-t^{r-1}$. Its inverse factor is kept as the last
    entry of $\cI_r$.
  \item Realize~\eqref{eq:gaussdelete}: expand $1-t^{r-1}$ by the finite quotient
    $(1-t)(1+t+\cdots+t^{r-2})$, read the summand $t^g$ as a distinguished letter
    $0$ with index $g$ among the letters $0$ of the word, delete this letter and
    record its position $i$, and compress $(1-t)\sum_it^i$ to $1-t^{n_1}$ by the
    finite quotient backwards. The inverse maps insert a letter $0$ at position $i$
    and count the letters $0$ before it.
  \item The slots $x,xt,\ldots,xt^{n_1}$ consist of the shared slots
    $xt,\ldots,xt^{n_1-1}$ and the exclusive slots $x$ and $xt^{n_1}$. Apply
    \Cref{lem:difference} backwards with $(a,b)=(1,t^{n_1})$, the scalar
    $x(1-t^{n_1})$ carrying the bit of $1-t^{n_1}$. We obtain
    $x^{-1}\bigl(\cK_{r-1,j}(x)\sqcup-\cK_{r-1,j}(tx)\bigr)$.
  \item On the \emph{unshifted branch} $\cK_{r-1,j}(x)$ apply the correspondence
    for $r-1$. On the \emph{shifted branch} $\cK_{r-1,j}(tx)$ adjoin the units for
    $1-xqtw_d$, $d\in\nu$, in cell order. Their inverse factors form
    $\cX_\nu(qtx)$, and we apply the correspondence for $r-1$ at $tx$. The
    binomials, which form $D_\nu(qtx)$, and the slots $\cX_\nu(qx)$ are carried
    along.
  \item For each ordered strip $c$ of length $r-1$, with vertical strip $S$, the
    shifted branch now
    carries the list
    \[
      \bigl[D_\nu(qtx),\ D_\nu(qx)^{-1},\ D_{\nu+S}(tx)^{-1}\bigr],
    \]
    each part in cell order. Apply the ordered product rule (\Cref{def:productrule})
    to identify it with the list
    \[
      \bigl[D_{\nu+S}(x)^{-1},\ J_{\nu,S}(x)\bigr],
    \]
    where $D_{\nu+S}(x)^{-1}$ is in cell order and $J_{\nu,S}$ is written as the
    pairs $(1-xb_i),(1-xa_i)^{-1}$ of \Cref{lem:addable} in the order of $i$. The two lists
    have the same value by~\eqref{eq:V4} and \Cref{lem:addable}, and the cancellations
    of \Cref{lem:addable} take place inside this single rearrangement.
  \item The unshifted branch gives $x^{-1}\cX_{\nu+S}(x)$ and the shifted branch
    gives $-x^{-1}\cX_{\nu+S}(x)\times J_{\nu,S}(x)$, with the same labels
    $\cA_\nu$, $\cI_{r-1}$ and $\cL(c)$. Apply \Cref{cor:residue}. The new cell
    $c_r$ is appended to the order, and its slot is the inverse factor of the
    residue.
\end{enumerate}

\begin{proof}[Proof of \Cref{prop:stripcorr}]
  All steps are signed correspondences: units, finite quotients, the deletion
  bijection of \Cref{lem:vertical}, \Cref{lem:difference}, \Cref{lem:roundtrip},
  \Cref{lem:reduce}, \Cref{lem:productrule} and \Cref{cor:residue}. For $r=1$,
  steps (a) and (b) realize~\eqref{eq:newton} at $y=tx$, steps (c) and (d)
  realize~\eqref{eq:v2labels} with $J_\nu$ in the form~\eqref{eq:V5}, and step
  (e) realizes \Cref{lem:addable} and the residue expansion. For $r\ge2$, steps
  (a)--(c) realize~\eqref{eq:V1}, steps (d) and (e) realize~\eqref{eq:V3},
  \eqref{eq:V4} and \Cref{lem:addable}, and step (f) is the residue expansion. The
  correspondence for $r-1$ is used only at $x$ and at $tx$.
\end{proof}

In step (e) for $r\ge2$ the same monomial can occur among the
binomials of $D_\nu(qtx)$ and among the inverse factors of both $D_\nu(qx)$ and $D_{\nu+S}(tx)$. For
instance, for $\nu=(1,1)$ and $S=\{(1,2)\}$ the monomial $xqt$ occurs in
$D_\nu(qx)$ and in $D_{\nu+S}(tx)$, and by \Cref{def:productrule} the
occurrence in $D_\nu(qx)$ is used first.
In the reverse direction, the units adjoined in step (d) are
removed by their own unit correspondences.

\subsection{Hook ratio}\label{sec:hookratio}
For a cell $c$ addable to a nonempty partition $\mu$ we write
$\lambda=\mu+c$ and identify $c$ with its weight. Then
$\kappa_{\mu,\varnothing}(c)=-c\,\rho_c(J_\mu)$. By \Cref{lem:addable} with
$S=\varnothing$,
\begin{equation}\label{eq:corners}
  J_\mu(x)=(1-x)\prod_{d}\bigl(1-xqtw_d\bigr)\prod_{c'}\bigl(1-xw_{c'}\bigr)^{-1},
\end{equation}
over the removable cells $d$ and the addable cells $c'$ of $\mu$, so
$\rho_c(J_\mu)$ is finite and nonzero, and $J_\mu((qtc)^{-1})$ is finite and nonzero
since $qtc$ is neither addable nor of the form $qtd$ with $d$ removable. Since
$c$ is removable in $\lambda$, the function $1/J_\lambda$ has a simple pole at
$x=(qtc)^{-1}$, by~\eqref{eq:corners} for $\lambda$.

\begin{lem}\label{lem:characterchange}
  Let $c=q^\alpha t^\beta$ be addable to $\mu\ne\varnothing$ and $\lambda=\mu+c$.
  Then
  \begin{equation}\label{eq:characterchange}
    \sum_{d\in\lambda}(U_d+V_d)-\sum_{d\in\mu}(U_d+V_d)
    =c^{-1}+qtc-M\bigl(B_\mu/c+c\bB_\mu+1\bigr).
  \end{equation}
\end{lem}

\begin{proof}
  The cell $c$ lies in row $\beta+1$ and column $\alpha+1$, and $\mu_{\beta+1}=\alpha$,
  $\mu'_{\alpha+1}=\beta$. Adding $c$ increases the arm of the cells
  $(\beta+1,k)$, $k\le\alpha$, and the leg of the cells $(i,\alpha+1)$, $i\le\beta$,
  by one, and adds the cell $c$ with $U_c=t$, $V_c=q$. In the row, $U_d$ becomes
  $q^{-1}U_d$ and $V_d$ becomes $qV_d$. In the column, $U_d$ becomes $tU_d$ and
  $V_d$ becomes $t^{-1}V_d$. With
  \[
    X=(q^{-1}-1)\sum_{\text{row}}U_d+(t^{-1}-1)\sum_{\text{column}}V_d
  \]
  and the linear map $\iota(u)=qt/u$ on monomials, the left side
  of~\eqref{eq:characterchange} is $X+\iota(X)+q+t$, because $V_d=\iota(U_d)$. For
  the cell $(\beta+1,k)$ we have $U_d=q^kt^{\mu'_k}/c$, and for $(i,\alpha+1)$ we
  have $V_d=q^{\mu_i}t^i/c$, so
  \[
    cX=\sum_{k=1}^{\alpha}(q^{k-1}-q^k)t^{\mu'_k}+\sum_{i=1}^{\beta}(t^{i-1}-t^i)q^{\mu_i}.
  \]
  Splitting $\mu$ into its first $\alpha$ columns and the cells of the first
  $\beta$ rows in the remaining columns,
  \[
    \begin{aligned}
      MB_\mu&=(1-q)\sum_{k=1}^\alpha q^{k-1}(1-t^{\mu'_k})+(1-t)\sum_{i=1}^\beta t^{i-1}(q^\alpha-q^{\mu_i})\\
      &=1-c-cX.
    \end{aligned}
  \]
  Hence $X=c^{-1}-1-MB_\mu/c$, and $\iota(X)=qtc-qt-Mc\bB_\mu$ since
  $\iota(Mw_d/c)=Mc/w_d$. Adding $q+t$ and using $q+t-1-qt=-M$
  gives~\eqref{eq:characterchange}.
\end{proof}

\begin{lem}\label{lem:hookratio}
  In the situation of \Cref{lem:characterchange},
  \begin{equation}\label{eq:hookratio}
    \frac{\prod_{d\in\lambda}(1-U_d)(1-V_d)}{\prod_{d\in\mu}(1-U_d)(1-V_d)}
    =\frac{M(1-c^{-1})(1-qtc)}{(1-qt)\,\rho_c(J_\mu)\,J_\mu((qtc)^{-1})},
  \end{equation}
  and consequently
  \begin{equation}\label{eq:onebox}
    \frac{A_\mu\,\kappa_{\mu,\varnothing}(c)}{A_\lambda}=(qt-c^{-1})\,\rho_{qtc}(1/J_\lambda).
  \end{equation}
\end{lem}

\begin{proof}
  For a Laurent polynomial $f=\sum_un_uu$ in $q$ and $t$ with integer
  coefficients, where $u$ runs over monomials, put
  $\cE(f)=\prod_u(1-u)^{n_u}$, defined when $n_u=0$ for $u=1$. Then
  $\cE(f+g)=\cE(f)\cE(g)$.
  Since $U_d,V_d\ne1$, the left side of~\eqref{eq:hookratio} is $\cE$ of the
  left side of~\eqref{eq:characterchange}, which is $X+\iota(X)+q+t$ in the
  notation of the proof of \Cref{lem:characterchange}, and $\cE(q+t)=M$. Put
  $\Lambda(v)=\frac{(1-v)(1-qtv)}{(1-qv)(1-tv)}=1-Mv+O(v^2)$, so that
  $J_\mu(x)=\prod_{d\in\mu}\Lambda(xw_d)$. Comparing the coefficients of $x$ in this
  product and in~\eqref{eq:corners} gives
  $MB_\mu=1+\sum_dqtw_d-\sum_{c'}w_{c'}$, so
  \[
    X=c^{-1}-1-\frac{MB_\mu}{c}=\sum_{c'\ne c}\frac{w_{c'}}{c}-\sum_d\frac{qtw_d}{c},\qquad
    \iota(X)=\sum_{c'\ne c}\frac{qtc}{w_{c'}}-\sum_d\frac{c}{w_d},
  \]
  and no monomial here equals $1$, since the addable cells are distinct and
  $qtw_d$ is not addable. By~\eqref{eq:corners}, $\cE(X)=(1-c^{-1})/\rho_c(J_\mu)$.
  Since $\Lambda(v)\to1$ as $v\to\infty$, comparing the leading terms in $x$ shows
  that $\mu$ has one more addable cell than removable cells and
  $\prod_{c'}w_{c'}=\prod_dqtw_d$. Writing every factor of~\eqref{eq:corners} at
  $x=(qtc)^{-1}$ as $1-u=-u(1-u^{-1})$, the monomials and signs therefore cancel,
  and the factor of $c'=c$ is $1-qt$. Hence
  $J_\mu((qtc)^{-1})=(1-qtc)/\bigl((1-qt)\cE(\iota(X))\bigr)$. This
  gives~\eqref{eq:hookratio}. Next, $J_\lambda(x)=J_\mu(x)\Lambda(xc)$
  gives $\rho_{qtc}(1/J_\lambda)=-M/((1-qt)J_\mu((qtc)^{-1}))$. Using
  $T_\lambda/T_\mu=c$, $\Pi_\lambda/\Pi_\mu=1-c$ and
  $(1-c^{-1})/(1-c)=-c^{-1}$,
  \[
    \begin{aligned}
      \frac{A_\mu\kappa_{\mu,\varnothing}(c)}{A_\lambda}
      &=\frac{-c\,\rho_c(J_\mu)}{c(1-c)}\cdot\frac{M(1-c^{-1})(1-qtc)}{(1-qt)\rho_c(J_\mu)J_\mu((qtc)^{-1})}\\
      &=(qt-c^{-1})\frac{-M}{(1-qt)J_\mu((qtc)^{-1})}.
    \end{aligned}\qedhere
  \]
\end{proof}

Now let $c=(c_1,\ldots,c_r)$ be an ordered strip over $\nu$, with vertical strip
$S$, and put $\mu_i=\nu+S_i$ and $\lambda=\mu_r=\nu+S$. Since
\[
  J_{\nu,S}(x)=J_{\nu+S}(x)\prod_{d\in S}\frac{1-xqw_d}{1-xqtw_d},
\]
\Cref{lem:hookratio} gives
\begin{equation}\label{eq:prod4}
  \begin{aligned}
    &\frac{A_\nu}{A_\lambda}\prod_{i=1}^r\kappa_{\nu,S_{i-1}}(c_i)\\
    &\qquad=\prod_{i=1}^r\Bigl[(qt-c_i^{-1})\,\rho_{qtc_i}(1/J_{\mu_i})\prod_{i'<i}\frac{1-qc_{i'}/c_i}{1-qtc_{i'}/c_i}\Bigr].
  \end{aligned}
\end{equation}
The extra factors are regular and nonzero because the $c_{i'}$ lie in distinct
rows and no $c_i$ lies diagonally below and to the right of an earlier $c_{i'}$.

We rewrite~\eqref{eq:prod4} in terms of removals from $\lambda$. Let
$\ell=\ell(\lambda)$ and
\[
  \eta_i=q^{\lambda_i-1}t^{i-1}\ (\text{the last cell of row }i),\qquad
  z_i=q^{-\lambda_i}t^{\ell-i},\qquad p=t^{-1}.
\]
Let $k_i$ be the row of $c_i$. Since the $c_{i'}$ lie in distinct rows,
$c_i=\eta_{k_i}$. At the removal of $c_i$ the cells of
$S\setminus S_i=\{c_{i+1},\ldots,c_r\}$ have been removed. Then
$J_{\mu_i}(x)^{-1}=J_\lambda(x)^{-1}\prod_{c'\in S\setminus S_i}\Lambda(xc')$, and at
$x=(qtc_i)^{-1}$ the pair factor of $c'\in S\setminus S_i$ with $c_i$ in~\eqref{eq:prod4}
equals $t^{-1}(1-xtc')/(1-xc')$. Its product with $\Lambda(xc')$ is
$t^{-1}(1-xqtc')/(1-xqc')$. The powers of $t^{-1}$ multiply to
$t^{-\binom r2}$. By~\eqref{eq:V5} for $\lambda$,
\begin{equation}\label{eq:reverseJ}
  \frac1{J_\lambda(x)}\prod_{c'\in S\setminus S_i}\frac{1-xqtc'}{1-xqc'}
  =\frac{1-xt^\ell}{1-x}\prod_{j:\,\eta_j\notin S\setminus S_i}\frac{1-xq\eta_j}{1-xqt\eta_j}.
\end{equation}
Cancel $1-xqt\eta_{k_i}$ against the normalization of $\rho_{qtc_i}$, multiply
by $qt(1-x)$ from the factor $qt-c_i^{-1}$, and evaluate at
$x=(qt\eta_{k_i})^{-1}$. The row $k_i$ gives $1-p$, the boundary factor
gives $1-t^{\ell-1}/(q\eta_{k_i})=1-z_{k_i}$, and every other row $j$ with
$\eta_j\notin S\setminus S_i$ gives $(1-p\eta_j/\eta_{k_i})/(1-\eta_j/\eta_{k_i})$.
Hence
\begin{equation}\label{eq:step6}
  \begin{aligned}
    &t^{\binom r2}\frac{A_\nu}{A_\lambda}\prod_{i}\kappa_{\nu,S_{i-1}}(c_i)\\
    &\qquad=\prod_{i=1}^r\Bigl[qt(1-p)(1-z_{k_i})\prod_{j\notin\{k_i,\ldots,k_r\}}
    \frac{1-p\eta_j/\eta_{k_i}}{1-\eta_j/\eta_{k_i}}\Bigr].
  \end{aligned}
\end{equation}

The right side of~\eqref{eq:step6} makes sense for every \emph{removal order}
of a set $I$ of $r$ rows of $\lambda$, that is, every listing
$(k_r,\ldots,k_1)$ of $I$, read in the order of removal. Call a removal
order \emph{standard} if no step removes a row $j$ while row $j+1$, of the same
length, is still present. Otherwise, at the first step that does, the numerator
$1-p\eta_{j+1}/\eta_j$ vanishes, because $\eta_{j+1}=t\eta_j$. The standard removal
orders are exactly the reversed ordered strips. All denominators are
differences of distinct monomials.

\begin{prop}\label{prop:hookcorr}
  Let $1\le r<m$ and $\lambda\vdash m$. There is a signed correspondence between
  the union of the sets $t^{\binom r2}q^{m-r}\cA_\nu\times\cI_r\times\cL(c)$,
  over all ordered strips $c$ over nonempty partitions $\nu$ whose vertical
  strips $S$ satisfy $\nu+S=\lambda$, and the union of the sets
  $q^{m-r}\cA_\lambda\times\cI_r\times\cL'(k)$, over all removal orders
  $k=(k_r,\ldots,k_1)$ of $r$-sets of rows of $\lambda$. Here $\cL'(k)$ is
  the factor list of the right side of~\eqref{eq:step6}, with base $(qt)^r$ and
  entries ordered as in the proof.
\end{prop}

\begin{proof}
  For each ordered strip the correspondence is the product rule between the
  following two lists, the right one taken for the reversed order. On the left
  is the list of $\cA_\nu$, then $\cI_r$, then the residue labels in
  chronological order (each starting with its own bit), with base including
  $t^{\binom r2}q^{m-r}$ and the $-c_i$. On the right is the list of
  $\cA_\lambda$, then $\cI_r$, the bits of $1-p$ in removal order, the bits of
  $1-z_{k_i}$ in removal order, and the pair factors of~\eqref{eq:step6} by
  removal and then by increasing other row, with base $q^{m-r}(qt)^r$. The slot
  labels of $\lambda$ are carried unchanged. Labels of orders that are not standard are
  paired by toggling their first vanishing binomial.

  The two lists have equal values by~\eqref{eq:step6}, so \Cref{lem:productrule}
  applies after orienting both lists. Orders that are not standard contain a binomial
  $1-1$, and the first one in list order is the vanishing numerator found above.
  From the right, the order is first tested for being standard, and $\nu$ is recovered by deleting the last
  cells of the removed rows.
\end{proof}

\subsection{Permutations and subsets}\label{sec:subsets}
After \Cref{prop:hookcorr} a label records the set $I$ of removed rows, its
removal order, the subset $Z\subseteq I$ of rows whose bit of $1-z_i$ is $1$,
and, for every unordered pair of rows met in~\eqref{eq:step6}, a numerator bit
and a denominator counter. Since $z_i=\eta_i^{-1}q^{-1}t^{\ell-1}$, the factor of a
pair $\{i,j\}$ with $i\in I$, $j\notin I$ (a \emph{cross pair}) is
\[
  \frac{1-p\eta_j/\eta_i}{1-\eta_j/\eta_i}=\frac{z_j-pz_i}{z_j-z_i},
\]
independent of the order. Its bit selects the \emph{winner} of the pair, which
is $i$ for bit $1$ and $j$ for bit $0$. For a pair inside $I$ we write the factor as
$(\eta_i-p\eta_j)/(\eta_i-\eta_j)$ with $i$ removed first. The term $\eta_i$
means that $i$ wins and $-p\eta_j$ that $j$ wins. The bit and the counter of a pair stay attached
to the unordered pair of rows. For a pair inside $I$ whose row removed first has the larger index, we
multiply numerator and denominator by $-1$ and exchange the bit, so that the
pair is written in increasing order.

A \emph{tournament} on a set of rows is a choice of a winner in every pair.

\begin{lem}\label{lem:tournament}
  A tournament on $N$ vertices whose numbers of wins are distinct is transitive,
  and its numbers of wins are $0,\ldots,N-1$.
\end{lem}

\begin{proof}
  The numbers of wins are distinct elements of $\{0,\ldots,N-1\}$, so they are
  all of them. The vertex with $N-1$ wins beats every other vertex, and removing
  it leaves a tournament on $N-1$ vertices with distinct numbers of wins.
\end{proof}

\begin{lem}[{\cite[Chapter~III, (1.4)]{Mac95}}]\label{lem:perm}
  For $r\ge0$ and distinct $\eta_1,\ldots,\eta_r$,
  \begin{equation}\label{eq:perm}
    \sum_{\sigma\in\fS_r}\prod_{k<l}\frac{\eta_{\sigma(k)}-p\eta_{\sigma(l)}}{\eta_{\sigma(k)}-\eta_{\sigma(l)}}
    =\prod_{i=1}^r(1+p+\cdots+p^{i-1}).
  \end{equation}
  The construction below gives a signed correspondence between the bits of
  $(1-p)^r$ times the labels of the left side, the numerators being expanded by
  winners, and the bits of $\prod_{i=1}^r(1-p^i)$.
\end{lem}

\begin{proof}
  Written in increasing order, the denominators form $\Delta_\eta^{-1}$, where
  $\Delta_\eta=\prod_{i<j}(\eta_i-\eta_j)$. Their counters are carried unchanged,
  and the construction acts on the numerators. A term of the expanded numerator
  chooses a winner in every pair. Its monomial is
  $\prod_i\eta_i^{\mathrm{wins}(i)}$ times $p$ to the number of pairs won by the
  endpoint removed later. Its sign is the sign of $\Delta_\eta$ at the
  tournament, that is, the sign of the permutation times $(-1)$ to the number of
  later winners.

  If two rows have the same number of wins, take the lexicographically first such
  pair and exchange the two row names, simultaneously in the tournament and in
  the removal order. The exponents and the number of later winners are unchanged,
  the sign changes, and the first equal pair is the same pair, so this is a
  sign-reversing involution.

  If all numbers of wins are distinct, the tournament is transitive by
  \Cref{lem:tournament}. Write the removal order relative to the decreasing
  winner order. The number of later winners is the inversion number of this
  relative permutation. Encode the permutation by its Lehmer code, whose entry of rank
  $i$, for $i=1,\ldots,r$, is the number of smaller labels to the right of the
  label of rank $i$ and lies in $\{0,\ldots,i-1\}$. It is decoded by inserting
  the labels in increasing rank. On the product side,
  $\Delta_\eta\prod_{i=1}^r(1+p+\cdots+p^{i-1})$ is expanded by a tournament and a
  code, and non-transitive tournaments are cancelled by the same exchange rule
  with the code fixed. Transitive tournaments with their codes cross. Then the
  units of $\Delta_\eta$ and its inverse are removed in lexicographic order of the
  pairs. Finally the bit of $1-p$ at removal index $i$ and the code entry of
  rank $i$ are combined to $1-p^i$ by the finite quotient, for
  $i=1,\ldots,r$ in this order. For $r=0$ both sides are $1$.
\end{proof}

The product rule matches the remaining scalars in the correspondence
\begin{equation}\label{eq:reflect}
  q^{m-r}(qt)^r\frac{\prod_{i=1}^r(1-p^i)}{\prod_{i=1}^{r-1}(1-t^i)}
  \ \rightleftarrows\
  q^m(-1)^rp^{\binom r2}(1-t^r),
\end{equation}
with binomials and inverse factors in increasing $i$. Orientation turns
$1-p^i$ into $-p^i(1-t^i)$. A label now records $I$, $Z$, the cross pairs and
the bit of $1-t^r$.

For a sequence $z=(z_1,\ldots,z_\ell)$ define
\[
  \Phi_I(z)=\prod_{i\in I,\ j\notin I}\frac{z_j-pz_i}{z_j-z_i},\qquad
  G_r(z)=\sum_{|I|=r}\prod_{i\in I}(1-z_i)\,\Phi_I(z),
\]
and let $e_k(z)$ be the elementary symmetric polynomial, labelled by $k$-subsets
$Z$.

\begin{lem}\label{lem:subset}
  For $0\le r\le \ell$,
  \begin{equation}\label{eq:subset}
    G_r(z)=\sum_{k=0}^r(-1)^kp^{k(\ell-r)}\gauss{\ell-k}{r-k}_p\,e_k(z),
  \end{equation}
  and the following rules give a signed correspondence between the two sides.
  The left side is labelled by $I$, $Z$ and the cross pairs, the right side by
  $Z$ and a binary word with $r-k$ letters $1$ and $\ell-r$ letters $0$.
\end{lem}

\begin{proof}
  Adjoin to the cross factors the units of the pairs inside $I$ and inside its
  complement, in lexicographic order of the pairs, so that all pairs of
  $\{1,\ldots,\ell\}$ carry a numerator and the denominators form
  $\Delta_z=\prod_{i<j}(z_i-z_j)$, all in increasing order and with counters in
  lexicographic order of pairs. In the reverse direction, these units are tested in the same
  lexicographic order (\Cref{sec:elementary}). A term of the numerator chooses
  $Z$ and a winner in every pair. Its monomial is $\prod_iz_i^{e_i}$ with
  \emph{adjusted exponent} $e_i$ equal to the number of wins of $i$ plus
  $\mathbf 1_{i\in Z}$, times $p$ to the number of cross pairs won by their
  endpoint in $I$. Its sign is the sign of $\Delta_z$ at the tournament times
  $(-1)^{|Z|}$.

  If two adjusted exponents agree, exchange the names of the lexicographically
  first such pair of rows in the tournament, in $I$ and in $Z$. The denominator
  counters stay attached to the pairs of indices. The monomial and the power of
  $p$ are unchanged and the sign changes. On the product side,
  $e_k(z)\Delta_z$ is expanded by $Z$ and a tournament, with the binary word
  fixed, and the same exchange is applied to the tournament and $Z$.

  Suppose that the adjusted exponents are distinct, and let $k=|Z|$. Add a
  vertex $*$ that loses to the rows of $Z$ and beats the other rows. In the
  enlarged tournament the row $i$ has $e_i$ wins and $*$ has $\ell-k$ wins. Since
  $\sum_ie_i=\binom \ell2+k=\binom{\ell+1}2-(\ell-k)$, the $e_i$ are $\{0,\ldots,\ell\}$
  minus $\ell-k$, so all numbers of wins are distinct, and the enlarged tournament
  is transitive by \Cref{lem:tournament}. Hence the tournament on the rows is
  transitive, and $Z$ consists of its first $k$ vertices, which win their
  $k(\ell-r)$ cross pairs. Conversely, a transitive tournament whose first $k$
  vertices form $Z$ has distinct adjusted exponents. Reading the remaining $\ell-k$ vertices in decreasing order,
  the membership in $I$ gives a binary word with $r-k$ letters $1$, and the cross
  pairs won by their endpoint in $I$ are exactly its inversions. Such a label
  crosses to the product side with the same tournament and $Z$, with $I$ replaced
  by this word. Conversely, the word on the same order, together with $Z$,
  recovers $I$. Finally the units of $\Delta_z$ and its inverse are removed,
  the first pair not at its crossing label in increasing order first.
\end{proof}

\subsection{The coefficient \texorpdfstring{$Q_r(\lambda)$}{Q}}\label{sec:incoming}
The strip and hook correspondences (\Cref{prop:stripcorr,prop:hookcorr}), the
correspondences of \Cref{lem:perm,lem:subset} and the
rearrangement~\eqref{eq:reflect} identify the labels of the right side of~\eqref{eq:channel} whose strips end in the shape $\lambda$
with the labels of
\begin{equation}\label{eq:incoming}
  \begin{aligned}
    Q_r(\lambda)&=q^m(-1)^rp^{\binom r2}(1-t^r)\,G_r(z)\\
    &=q^m(-1)^rp^{\binom r2}(1-t^r)\sum_{k=0}^r(-1)^kp^{k(\ell-r)}\gauss{\ell-k}{r-k}_pe_k(z)
  \end{aligned}
\end{equation}
times $\cA_\lambda\times\cX_\lambda(x)$. If $\ell<r$ there is no set $I$ and both
$Q_r(\lambda)$ and $P_r(\lambda)$ vanish. For example, for $\lambda=(2,1)$ and
$r=2$, $Q_2=q^3p(1-t^2)(1-t/q^2)(1-q^{-1})=(1-t^2)(1-q^2/t)(1-q)=P_2$.

\subsection{Finite convolutions and the coefficients \texorpdfstring{$P_r(\lambda)$}{P}}\label{sec:conv}
For $s\ge0$ and a variable $\bar y$,
\begin{align}
  \sum_{j=0}^s(-1)^jp^{\binom j2}\gauss sj_p(\bar y;p)_{s-j}&=(-\bar y)^sp^{\binom s2},\label{eq:S0}\\
  \sum_{j=0}^s(-1)^jp^{\binom j2-j}\gauss sj_p(\bar y;p)_{s-j}&=(-\bar y)^sp^{\binom s2}\notag\\
  &\qquad-p^{-1}(1-p^s)(-\bar y)^{s-1}p^{\binom{s-1}2},\label{eq:S1}
\end{align}
the last term being absent for $s=0$. We label the left sides as follows. Write
$[s]=\{0,\ldots,s-1\}$. The binary word in $\gauss sj_p$ is given by the set
$\cU\subseteq[s]$ of positions of its letters $1$, so that
$p^{\binom j2}\gauss sj_p=\sum_{|\cU|=j}p^{\sum_{i\in\cU}(s-1-i)}$. The factors of
$(\bar y;p)_{s-j}$ are indexed by the elements of $[s]\setminus\cU$ in increasing
order, and the selected factors form a set $\cS\subseteq[s]\setminus\cU$. The
factor of the element $i$ is $1-\bar y p^{\pos(i)}$, where $\pos(i)$ is the position
of $i$ in $[s]\setminus\cU$ counted from zero. A bit $\epsilon\in\{0,1\}$
distinguishes~\eqref{eq:S0} ($\epsilon=0$) from~\eqref{eq:S1} ($\epsilon=1$).
The signed weight of $(\epsilon,\cU,\cS)$ is
\begin{equation}\label{eq:convweight}
  (-1)^{|\cU|+|\cS|}\,\bar y^{|\cS|}\,
  p^{\sum_{i\in\cU}(s-1-i-\epsilon)+\sum_{i\in\cS}\pos(i)}.
\end{equation}

\begin{lem}\label{lem:conv}
  The following rules define a sign-reversing, weight-preserving involution on
  the labels $(\epsilon,\cU,\cS)$ other than $(0,\varnothing,[s])$,
  $(1,\varnothing,[s])$ and, if $s>0$, $(1,\varnothing,[s]\setminus\{0\})$ and
  $(1,\{s-1\},[s]\setminus\{s-1\})$.
  \begin{enumerate}[label=(\roman*)]
    \item If at least $\epsilon+1$ elements of $[s]$ are not in $\cS$, toggle the
      membership in $\cU$ of the $(\epsilon+1)$st such element from the right.
    \item If $\epsilon=1$ and exactly one element of $[s]$ is not in $\cS$, pair
      $(1,\{i\},[s]\setminus\{i\})$ with $(1,\varnothing,[s]\setminus\{i+1\})$ for
      $0\le i<s-1$.
  \end{enumerate}
  In particular~\eqref{eq:S0} and~\eqref{eq:S1} hold.
\end{lem}

\begin{proof}
  Fix $\epsilon$ and $\cS$, and put $C=[s]\setminus\cS$ and
  $j_C(u)=\#\{u'\in C:u'>u\}$. Since $\pos(f)=f-\#\{u\in\cU:u<f\}$ and
  $s-1-u=\#\{f\in\cS:f>u\}+j_C(u)$, the weight~\eqref{eq:convweight} equals
  \[
    (-\bar y)^{|\cS|}p^{\sum_{f\in\cS}f}\prod_{u\in\cU}\bigl(-p^{j_C(u)-\epsilon}\bigr).
  \]
  Hence the labels with given $\epsilon$ and $\cS$ are the terms of
  $(-\bar y)^{|\cS|}p^{\sum_{f\in\cS}f}\prod_{j=0}^{|C|-1}(1-p^{j-\epsilon})$, the
  element $u\in C$ with $j_C(u)=j$ choosing between $1$ and $-p^{j-\epsilon}$. If
  $|C|>\epsilon$, rule (i) toggles the factor $1-p^0$, which reverses the sign and
  preserves the weight, and the chosen element depends only on $\epsilon$ and
  $\cS$. If $\epsilon=1$ and $C=\{i\}$, the labels with $\cU=\varnothing$ and
  $\cU=\{i\}$ have weights $(-\bar y)^{s-1}p^{\binom s2-i}$ and
  $-(-\bar y)^{s-1}p^{\binom s2-i-1}$, so rule (ii) pairs the second for $i$ with
  the first for $i+1$. The unmatched labels are the four listed ones, of weights
  $(-\bar y)^sp^{\binom s2}$ (twice), $(-1)^{s-1}\bar y^{s-1}p^{\binom s2}$ and
  $(-1)^s\bar y^{s-1}p^{\binom s2-s}$. The last two sum to the second term
  of~\eqref{eq:S1}.
\end{proof}

We now prove $Q_r(\lambda)=P_r(\lambda)$ by a signed correspondence. Fix $\lambda$
with $\ell$ rows. The correspondence realizes the identity
$\sum_{r=1}^{\ell}Q_r(\lambda)\BN_{\ell-r}(y)=N_\lambda(y)$ and compares
coefficients in the basis $(\BN_j)$, as in~\eqref{eq:newton}. Let
$\cY_r(\lambda)$ be the set of labels of $Q_r(\lambda)$
in~\eqref{eq:incoming}: a set $Z$ of $k$ rows, a binary word, and the bit of
$1-t^r$. Let $\cY_0(\lambda)$ be the analogous set for $r=0$, whose two bits
of $1-t^0=1-1$ are paired.

\begin{prop}\label{prop:recovery}
  There is a signed correspondence
  $\phi:\coprod_{r=1}^\ell\cY_r(\lambda)\rightleftarrows\coprod_{r=1}^\ell\cP_r(\lambda)$
  that pairs every label with a label of the same $r$. It
  therefore restricts to signed correspondences $\cY_r(\lambda)\rightleftarrows\cP_r(\lambda)$, and in
  particular $Q_r(\lambda)=P_r(\lambda)$.
\end{prop}

\begin{proof}
  Put $\bar y=yt^{\ell-1}$, so that $\BN_{\ell-r}(y)=(\bar y;p)_{\ell-r}$. The correspondence is the
  composite of four steps. Every intermediate label carries a conversion word,
  and every step preserves its final index, although the second step may
  change the value of $r$ read from the label. A label of $\cY_r(\lambda)$
  enters the first step at the crossing label, of final index $\ell-r$, and a label
  of $\cP_r(\lambda)$ has final index $\ell-r$. Hence paired labels have
  the same $r$.

  First, for $r\ge1$, multiply each label of $\cY_r(\lambda)$ by the
  expansion and conversion of $\BN_{\ell-r}(y)$ by \Cref{lem:roundtrip}(a): the
  label itself corresponds to the crossing label, which has final index $\ell-r$.
  By \Cref{lem:roundtrip}(a) this step preserves the final index. Adjoin also the labels of $\cY_0(\lambda)$ with an arbitrary expansion and
  conversion of $\BN_\ell(y)$. They are paired by toggling the bit of $1-t^0$,
  whatever their expansion and conversion.

  Second, for a label whose set $Z$ has $k$ elements, put $s=\ell-k$ and
  $j=r-k$. After removing the common factor
  $q^mp^{\binom k2+k(\ell-k)}\prod_{i\in Z}z_i$, the identity
  $\binom{k+j}2+k(\ell-k-j)=\binom k2+k(\ell-k)+\binom j2$ and the bit of
  $1-t^r=1-p^{-k-j}$ show that the labels are exactly the labels
  $(\epsilon,\cU,\cS)$ of \Cref{lem:conv}, with exterior factor
  $(-1)^\epsilon p^{-k\epsilon}$, each with a conversion word for $y^{|\cS|}$.
  Apply \Cref{lem:conv}, keeping the conversion word. This preserves the power of
  $y$ and the final index, while $r$ may change.

  Third, the unmatched labels correspond to unreduced labels of $N_\lambda(y)$ of
  nonnegative degree, with row set $\{1,\ldots,\ell\}\setminus Z$ and with the same
  conversion word, as in the following table.
  \[
    \begin{array}{ccccc}
      \toprule
      \epsilon&\cU&\cS&\text{branch}&\text{weight}\\\midrule
      0&\varnothing&[s]&0&\bar y^s\\
      1&\varnothing&[s]&2&-p^{-k}\bar y^s\\
      1&\varnothing&[s]\setminus\{0\}&3&p^{-k}\bar y^{s-1}\\
      1&\{s-1\}&[s]\setminus\{s-1\}&1&-p^{-\ell}\bar y^{s-1}\\\bottomrule
    \end{array}
  \]
  Indeed, since $yv_i=\bar y/z_i$, $t/y=p^{-\ell}\bar y^{-1}$ and
  $\prod_iz_i=q^{-m}p^{-\binom \ell2}$, the definition of unreduced labels shows that,
  after removing $(-1)^sq^mp^{\binom \ell2}\prod_{i\in Z}z_i$, the unreduced label of
  each row has the weight in the last column. By \Cref{lem:conv} and
  $\binom k2+ks+\binom s2=\binom \ell2$, this is also the weight of the unmatched
  label times its exterior factor. When $s=0$ only the first two rows occur.
  Unreduced labels of degree $-1$ carry no conversion word and do not occur. When $k=0$
  and $j=0$, the first two rows are the unreduced labels of degree $\ell$, which are
  paired by \Cref{lem:reduce}, and correspond to $\cY_0(\lambda)$.

  Finally, apply \Cref{lem:reduce} and attach to each reduced label the
  conversion word it carries. This gives a $P_{r'}$-label with $\ell-r'$ equal to
  the final index.
\end{proof}

\subsection{The case $r=m$}\label{sec:casem}
\begin{lem}\label{lem:casem}
  For $m\ge1$ there is a signed correspondence
  $\cF_{m,m}(x)\rightleftarrows\cC_{m,m}(x)$.
\end{lem}

\begin{proof}
  A partition of $m$ has at least $m$ rows only if it is $(1^m)$, so
  $\cF_{m,m}=\cP_m((1^m))\times\cA_{(1^m)}\times\cX_{(1^m)}(x)$. For $\lambda=(1^m)$
  we have $\ell=m$, and a $P_m$-label has final index $0$, so its conversion
  word consists of stays, each multiplying by $\xi_1^{-1}=t^{1-m}$. Deleting the
  word therefore identifies the $P_m$-labels with the reduced labels, their
  weights evaluated at $y_0=t^{1-m}$. Apply \Cref{lem:reduce} backwards to reach
  unreduced labels at $y=y_0$. There the branches $2$ and $3$ with equal row sets have
  opposite weights, since $t/y_0=t^m$, and are paired. Branches $0,1$ are the
  bits of $1-t^m$ times the labels of $R_{(1^m)}(y_0)$, which gives
  \[
    P_m((1^m))=N_{(1^m)}(y_0)=(1-t^m)\prod_{i=0}^{m-1}(1-qt^{-i}).
  \]
  In the column $(1^m)$ the factors $U$ are $1-t^i$, $1\le i\le m$, and the
  factors $V$ are $1-qt^{-i}$, $0\le i<m$. We order them in this way, so that the
  $V$'s correspond to the factors of $R_{(1^m)}$ in reverse row order. The bit of
  $1-t^m$ goes to the last $U$, and the bits of $\Pi_{(1^m)}=\prod_{i=1}^{m-1}(1-t^i)$
  go to the other $U$'s in order. Remove the units, first at the last $U$, then
  at the $V$'s in order, then at the other $U$'s in increasing order. What remains
  is the base $T_{(1^m)}=t^{\binom m2}$ and the slots $x,xt,\ldots,xt^{m-1}$, which
  is $\cC_{m,m}(x)$.
\end{proof}

\subsection{Proof of \texorpdfstring{\Cref{prop:channel}}{Proposition 5.1}}\label{sec:channelproof}
Let $r<m$. Read from the right side of~\eqref{eq:channel}, the correspondence is
the composite of the following correspondences, in this order.
\begin{enumerate}[label=(\alph*)]
  \item For each $\nu$, the strip correspondence (\Cref{prop:stripcorr}),
    carrying the monomial $t^{\binom r2}q^{m-r}$.
  \item The hook correspondence (\Cref{prop:hookcorr}).
  \item The rewriting of the pair factors at the start of \Cref{sec:subsets} and
    the permutation correspondence
    (\Cref{lem:perm}).
  \item The scalar rearrangement~\eqref{eq:reflect}.
  \item The subset correspondence (\Cref{lem:subset}).
  \item The convolution and Newton comparison (\Cref{prop:recovery}).
\end{enumerate}
Read from the left side, the same steps are applied in the opposite order. The case $r=m$ is \Cref{lem:casem}.

All sets involved are finite unions of products of factor lists and finite
sets of polynomial labels. For $x$ a monomial in $q,t$, every inverse factor is $(1-u)^{-1}$ with $u\ne1$ a
monomial in $q$ and $t$, by \Cref{lem:addable} and the
distinctness of rows in~\eqref{eq:step6}. By \Cref{lem:factorfinite} every set
has finite fibres, so \Cref{lem:compose} applies. The
recursion is well founded: the strip correspondence for $r$ uses only the one
for $r-1$, and the pole correspondence for $j$ pairs uses only the one for $j-1$
pairs. \qed
\section{The bijection}\label{sec:bijection}

This section composes the correspondences of \Cref{sec:channel} into
correspondences between hook labels and path labels, defines $\Omega_n$ by the
involution principle and deduces \Cref{cor:valleys}.

\subsection{Pieces and paths}

\begin{prop}\label{prop:PQT}
  For $m\ge1$ and $1\le r\le m$ there is a signed correspondence
  $\cF_{m,r}(x)\rightleftarrows\cC_{m,r}(x)$. Consequently there is a signed
  correspondence
  \[
    \Gamma_{q,t}:\ \cW_m(q,t;x)\ \rightleftarrows\ \coprod_{r=1}^m\cC_{m,r}(q,t;x).
  \]
\end{prop}

\begin{proof}
  By induction on $m$. For $r=m$ this is the second part of
  \Cref{prop:channel}. For $r<m$ take the composite of~\eqref{eq:channel}, the
  correspondences $\cF_{m-r,j}(qx)\rightleftarrows\cC_{m-r,j}(qx)$ given by
  induction (applied to the second factor, the first layer $\cK_{r,j}(x)$ being
  kept), and the bijection of \Cref{lem:zeros} read backwards. Composing with
  \Cref{lem:refine} gives $\Gamma_{q,t}$.
\end{proof}

Since all path labels have sign $+$, \Cref{rmk:fixed} applies. So
$\Gamma_{q,t}$ restricts to a sign-reversing involution on the elements of
$\cW_m$ that it pairs, and the remaining elements, which have sign $+$, are in
weight-preserving bijection with the path labels.

\begin{proof}[Proof of \Cref{cor:gh}]
  By \Cref{prop:PQT}, \Cref{lem:values} and~\eqref{eq:Hmr}, for every $r$,
  \[
    F_{m,r}(x)=C_{m,r}(x).
  \]
  Summing over $r$ and using \Cref{sec:components} gives the second statement,
  and the coefficient of $x^0$ gives the first, by \Cref{lem:height}.
\end{proof}

\subsection{The walk}
Fix $n\ge1$ and write $\cW_n=\cW_n(q,t;x)$ and
$\cC_n(q,t;x)=\coprod_r\cC_{n,r}(q,t;x)$. The sets $\cC_n(q,t;x)$ and
$\cC_n(t,q;x)$ consist of the same path labels of size $n$ and differ
only in their weights. Let $\Gamma_{t,q}$ be the correspondence of
\Cref{prop:PQT} with $q$ and $t$ interchanged, built with the same order
$\succ$. By \Cref{lem:transpose}, $\tau$ identifies $\cW_n$ with
$\cW_n(t,q;x)$ preserving signs and weights. Extend $\tau$ by the identity of
$\cC_n(t,q;x)$ to a bijection
\[
  \widetilde\tau:\ \cW_n\sqcup\cC_n(t,q;x)\ \longrightarrow\
  \cW_n(t,q;x)\sqcup\cC_n(t,q;x).
\]
On $\cW_n$ we then have two correspondences whose path labels have sign
$+$,
\[
  \phi=\Gamma_{q,t}:\cW_n\rightleftarrows\cC_n(q,t;x)\qand
  \psi=\widetilde\tau^{-1}\circ\Gamma_{t,q}\circ\widetilde\tau:
  \cW_n\rightleftarrows\cC_n(t,q;x).
\]
Let $\bar\phi$ be the involution of $\cW_n$ with $\bar\phi(u)=\phi(u)$ if
$\phi(u)\in\cW_n$ and $\bar\phi(u)=u$ otherwise. Its fixed point set is
$\mathrm{Fix}_\phi=\phi(\cC_n(q,t;x))$. Define $\bar\psi$ and
$\mathrm{Fix}_\psi=\psi(\cC_n(t,q;x))$ in the same way.

\begin{defn}\label{def:Omegan}
  Let $\theta$ be a path label of size $n$. Regard $\theta$
  as an element of $\cC_n(q,t;x)$, put $u=\phi(\theta)$ and repeat: if
  $u\in\mathrm{Fix}_\psi$, stop, and otherwise replace $u$ by
  $\bar\phi(\bar\psi(u))$. By \Cref{prop:Omegan} this process stops, and we define
  $\Omega_n(\theta)=\psi(u)$, a path label of size $n$. Define $\Omega'_n(\theta)$ in
  the same way with the roles of $\phi$ and $\psi$ exchanged: regard $\theta$ as
  an element of $\cC_n(t,q;x)$, start with $u=\psi(\theta)$, replace $u$ by
  $\bar\psi(\bar\phi(u))$ until $u\in\mathrm{Fix}_\phi$, and put
  $\Omega'_n(\theta)=\phi(u)$. We identify $\gamma\in\Dyck_n$ with the path label
  with the height data of $\gamma$ and counter sum $0$. For $n=0$ put
  $\Omega_0=\Omega'_0=\mathrm{id}$.
\end{defn}

The walk computing $\Omega_3(010)=011$ is described in \Cref{ex:three}.

\begin{prop}\label{prop:Omegan}
  The maps $\Omega_n$ and $\Omega'_n$ are inverse bijections of the set of path labels
  of size $n$. They preserve the counter sum, and
  \[
    \area(\Omega_n(\theta))=\dinv(\theta)\qand\dinv(\Omega_n(\theta))=\area(\theta).
  \]
  In particular $\Omega_n$ and $\Omega'_n$ restrict to inverse bijections of $\Dyck_n$
  that exchange $\area$ and $\dinv$.
\end{prop}

\begin{proof}
  All steps preserve weights. The elements of $\cW_n$ whose weight equals the
  weight $q^{\area(\theta)}t^{\dinv(\theta)}x^{k(\theta)}$ of
  $\theta\in\cC_n(q,t;x)$ form a finite set by \Cref{lem:factorfinite}.
  Consider the graph on this set with an edge $\{u,\bar\phi(u)\}$ for
  $u\notin\mathrm{Fix}_\phi$ and an edge $\{u,\bar\psi(u)\}$ for
  $u\notin\mathrm{Fix}_\psi$, the two kinds of edges being distinguished. Every
  vertex has degree at most two, and $u_0=\phi(\theta)$ has no $\bar\phi$-edge.
  The walk of \Cref{def:Omegan} follows the path from $u_0$, alternating $\bar\psi$-
  and $\bar\phi$-edges, so it cannot enter a cycle and stops at the other end
  $u_*$ of the path. Every edge joins elements of opposite signs and $u_0$ is
  positive. If the last edge were a $\bar\psi$-edge, then $u_*$ would have no
  $\bar\phi$-edge, so $u_*\in\mathrm{Fix}_\phi$ would be positive, while the
  path, beginning and ending with $\bar\psi$-edges, would have odd length and
  $u_*$ would be negative. Hence the walk stops at $u_*\in\mathrm{Fix}_\psi$,
  and $\Omega_n(\theta)$ is defined.

  The output $\theta'=\psi(u_*)$ has the same weight as $\theta$, and its weight
  as an element of $\cC_n(t,q;x)$ is
  $t^{\area(\theta')}q^{\dinv(\theta')}x^{k(\theta')}$. Hence
  $k(\theta')=k(\theta)$, $\area(\theta')=\dinv(\theta)$ and
  $\dinv(\theta')=\area(\theta)$. The same argument with $\phi$ and $\psi$
  exchanged shows that $\Omega'_n$ is defined. The walk of $\Omega'_n$ from $\theta'$
  starts at $\psi(\theta')=u_*$, follows the path above in the opposite
  direction and stops at $u_0$, so $\Omega'_n(\theta')=\theta$. In the same way
  $\Omega_n(\Omega'_n(\theta))=\theta$. Since $\Omega_n$ and $\Omega'_n$ preserve the counter sum,
  they restrict to the labels with counter sum $0$, which are the area words by
  \Cref{lem:height}.
\end{proof}

\begin{proof}[Proof of \Cref{thm:main}]
  This is \Cref{prop:Omegan}. The inverse $\Omega_n^{-1}=\Omega'_n$ is computed by the walk
  with $\phi$ and $\psi$ exchanged.
\end{proof}

\begin{rmk}\label{rmk:involution}
  An involution exchanging $\area$ and $\dinv$ is obtained from $\Omega_n$ by
  comparing the two statistics: let $I_n(\gamma)$ be $\Omega_n(\gamma)$,
  $\gamma$ or $\Omega_n^{-1}(\gamma)$ according as $\area(\gamma)$ is smaller than,
  equal to or larger than $\dinv(\gamma)$. If $\area(\gamma)<\dinv(\gamma)$, then
  $\gamma'=\Omega_n(\gamma)$ has $\area(\gamma')>\dinv(\gamma')$, so
  $I_n(\gamma')=\gamma$, and symmetrically. Hence $I_n$ is an involution
  exchanging $\area$ and $\dinv$, and its fixed points are the paths with
  $\area=\dinv$. It agrees with $\Omega_n$ for $n\le4$ but not for $n=5$
  (\Cref{ex:small}).
\end{rmk}

\subsection{Zero valleys}
Let $a=(a_1,\ldots,a_N)$ be an area word. A \emph{valley} of $a$ is an index
$i\ge2$ with $a_i\le a_{i-1}$, that is, a north step that follows an east step.
For a set $Z$ of valleys of $a$, whose elements we call \emph{zero valleys}, put
\[
  \dinv(a,Z)=\#\{i<j:a_i=a_j,\ j\notin Z\}+\#\{i<j:a_i=a_j+1,\ i\notin Z\}.
\]
This is the $\dinv$ of D'Adderio, Iraci and Vanden Wyngaerd~\cite[Definition~4.4]{DIV19} for the
path whose valleys in $Z$ are labelled zero and which has no other
decorations.

\begin{cor}\label{cor:valleys}
  Let $n\ge1$ and $k\ge0$, and let $\chi$ be the bijection
  of~\cite[Proposition~8.1]{Sym} from the pairs $(a,Z)$, where $a$ is an area
  word of length $n+k$ and $Z$ is a set of $k$ valleys of $a$, to the path
  labels of size $n$ with counter sum $k$. Then $\chi^{-1}\circ\Omega_n\circ\chi$ is a
  bijection of these pairs that exchanges $\sum_ia_i$ and $\dinv(a,Z)$. For
  $k=0$ it is the map $\Omega_n$ of \Cref{thm:main}.
\end{cor}

\begin{proof}
  By~\cite[Proposition~8.1]{Sym}, $\sum_ia_i=\area(\chi(a,Z))$ and
  $\dinv(a,Z)=\dinv(\chi(a,Z))$. By \Cref{prop:Omegan}, $\Omega_n$ restricts to a
  bijection of the path labels of size $n$ with counter sum $k$ that
  exchanges $\area$ and $\dinv$. For $k=0$ we have $Z=\varnothing$, and the
  proof of~\cite[Proposition~8.1]{Sym} shows that $\chi(a,\varnothing)$ is the
  height data of $a$, which \Cref{def:Omegan} identifies with $a$.
\end{proof}

\subsection{Conventions}\label{sec:conventions}
For reference, we collect the rules that determine the construction. All of
them are stated above.
\begin{enumerate}[label=(C\arabic*)]
  \item Counters are oriented by the order $\succ$ on the actual monomials
    (\Cref{def:factorlabels}), also in the version with $q$ and $t$ interchanged. A
    product of correspondences is formed in the written order, and units adjoined
    or removed together are tested in the stated order
    (\Cref{sec:signed,sec:elementary}).
  \item The ordered product rule assigns each binomial to the earliest still
    unassigned inverse factor with the same monomial, acts on the first assigned
    pair away from its crossing label, and otherwise crosses by occurrence order
    (\Cref{def:productrule}). A binomial $1-1$ is toggled first.
  \item Cells $(i,j)$ are ordered lexicographically. At a cell the binomial
    $1-w_d$ precedes $(1-U_d)^{-1}$ and $(1-V_d)^{-1}$. Slots form a separate list in
    cell order (\Cref{def:hooklabel}).
  \item The Gaussian identity~\eqref{eq:gaussdelete} deletes the distinguished
    letter $0$ and records its position, both counted from zero (step (b) for
    $r\ge2$ in \Cref{sec:stripcorr}).
  \item Reduction follows \Cref{lem:reduce}. Newton round trips act at the first factor
    not taken with an advance, or at the first step from the right that is not a
    selected advance (\Cref{lem:roundtrip}). Refinement toggles the last step
    (\Cref{lem:refine}).
  \item The pairs are ordered by the top rows of their blocks, the new-row pair
    being last, as in \Cref{lem:addable}. Partial fractions follow
    \Cref{lem:pole}.
  \item The strip correspondence adjoins and removes units in the orders of
    \Cref{sec:stripcorr}. In its step (e) for $r\ge2$ the lists are
    \[
      [D_\nu(qtx),\,D_\nu(qx)^{-1},\,D_{\nu+S}(tx)^{-1}]\qand[D_{\nu+S}(x)^{-1},\,J_{\nu,S}(x)],
    \]
    each part in the order of cells or pairs.
  \item The hook correspondence uses the lists of \Cref{prop:hookcorr}.
  \item Tournaments exchange the lexicographically first pair of rows with equal
    (adjusted) exponents. Codes are decoded by insertion in increasing rank. Units
    of Vandermonde products are removed in lexicographic order. Finite quotients
    are applied for $i=1,\ldots,r$ (\Cref{lem:perm,lem:subset}).
  \item The convolution toggles the $(\epsilon+1)$st element from the right
    outside $\cS$, or shifts as in \Cref{lem:conv}(ii). In the first step of the
    proof of \Cref{prop:recovery}, the labels with $r=0$ are paired by the bit of
    $1-t^0$ before any other rule.
  \item For $r=m$, units are removed in the order of \Cref{sec:casem}.
  \item The transposition $\tau$ moves each cell to its transpose, exchanges the
    counters of $U$ and $V$, and exchanges the entries of the boundary label
    (\Cref{lem:transpose}), and is extended by the identity on path labels.
    The walk of $\Omega_n$ starts with $\Gamma_{q,t}$ and that of $\Omega_n^{-1}=\Omega'_n$
    with $\psi$ (\Cref{def:Omegan}).
\end{enumerate}
\section{Examples}\label{sec:examples}

We record some values of $\Omega_n$, computed with the rules of
\Cref{sec:conventions}. A \emph{hook move} is one application of $\bar\psi$ or
of $\bar\phi$ in the walk of \Cref{def:Omegan}. The initial application of $\phi$
(or $\psi$) and the final application of $\psi$ (or $\phi$) are not counted.
A hook label in $\cW_n(q,t;x)$ is described by its
shape, its boundary label, the cells whose binomial $1-w_d$ has bit $1$, and the
list of counter pairs $(U_d,V_d)$ in cell order. Except in
\Cref{ex:counters}, all slot counters and all counters of path labels are
zero.

\begin{figure}[htbp]
  \centering
  \begin{tikzpicture}[scale=0.5]
    \begin{scope}[shift={(0.0,0.0)}]
      \draw[black!25,very thin] (0,0) grid (3,3);
      \draw[black!45,dashed] (0,0) -- (3,3);
      \draw[very thick] (0,0) -- (0,1) -- (1,1) -- (1,2) -- (2,2) -- (2,3) -- (3,3);
    \end{scope}
    \node[font=\small] at (1.5,-0.6) {$000$};
    \node[font=\small] at (1.5,-1.35) {$(0,3)$};
    \draw[<->,thick] (3.4,1.5) -- (4.6,1.5);
    \begin{scope}[shift={(5.0,0.0)}]
      \fill[black!15] (0,1) rectangle (1,2);
      \fill[black!15] (0,2) rectangle (1,3);
      \fill[black!15] (1,2) rectangle (2,3);
      \draw[black!25,very thin] (0,0) grid (3,3);
      \draw[black!45,dashed] (0,0) -- (3,3);
      \draw[very thick] (0,0) -- (0,1) -- (0,2) -- (0,3) -- (3,3);
    \end{scope}
    \node[font=\small] at (6.5,-0.6) {$012$};
    \node[font=\small] at (6.5,-1.35) {$(3,0)$};
    \begin{scope}[shift={(10.0,0.0)}]
      \fill[black!15] (1,2) rectangle (2,3);
      \draw[black!25,very thin] (0,0) grid (3,3);
      \draw[black!45,dashed] (0,0) -- (3,3);
      \draw[very thick] (0,0) -- (0,1) -- (1,1) -- (1,2) -- (1,3) -- (3,3);
    \end{scope}
    \node[font=\small] at (11.5,-0.6) {$001$};
    \node[font=\small] at (11.5,-1.35) {$(1,1)$};
    \begin{scope}[shift={(15.0,0.0)}]
      \fill[black!15] (0,1) rectangle (1,2);
      \draw[black!25,very thin] (0,0) grid (3,3);
      \draw[black!45,dashed] (0,0) -- (3,3);
      \draw[very thick] (0,0) -- (0,1) -- (0,2) -- (2,2) -- (2,3) -- (3,3);
    \end{scope}
    \node[font=\small] at (16.5,-0.6) {$010$};
    \node[font=\small] at (16.5,-1.35) {$(1,2)$};
    \draw[<->,thick] (18.4,1.5) -- (19.6,1.5);
    \begin{scope}[shift={(20.0,0.0)}]
      \fill[black!15] (0,1) rectangle (1,2);
      \fill[black!15] (1,2) rectangle (2,3);
      \draw[black!25,very thin] (0,0) grid (3,3);
      \draw[black!45,dashed] (0,0) -- (3,3);
      \draw[very thick] (0,0) -- (0,1) -- (0,2) -- (1,2) -- (1,3) -- (3,3);
    \end{scope}
    \node[font=\small] at (21.5,-0.6) {$011$};
    \node[font=\small] at (21.5,-1.35) {$(2,1)$};
  \end{tikzpicture}
  \caption{The map $\Omega_3$. Each path is shown with its area word and its pair $(\area,\dinv)$. Arrows join the paths exchanged by $\Omega_3$, and $001$ is fixed.}\label{fig:omega3}
\end{figure}
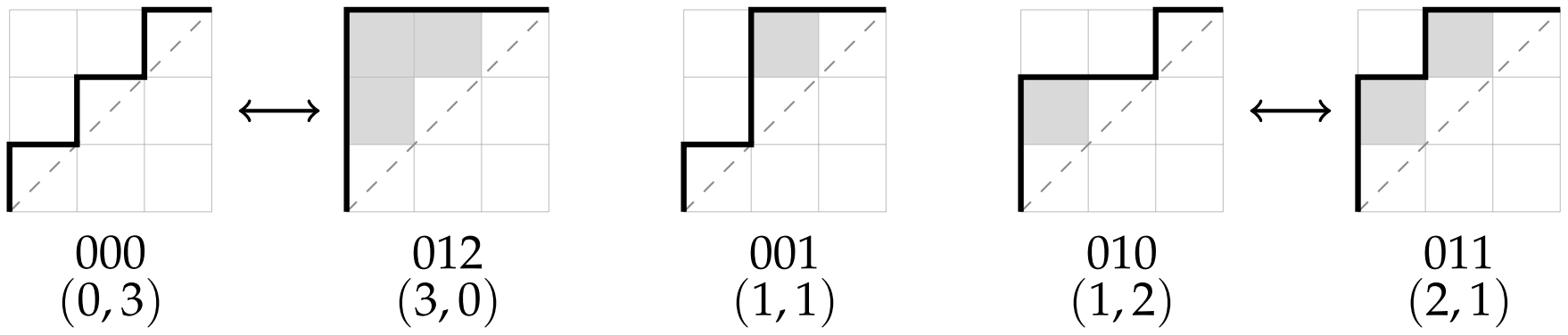

\begin{exam}\label{ex:small}
  For $n\le4$ the map $\Omega_n$ is an involution, with the orbits
  \[
    \Omega_3:\ 000\leftrightarrow012,\quad 001\circlearrowleft,\quad 010\leftrightarrow011,
  \]
  \[
    \begin{gathered}
      \Omega_4:\ 0000\leftrightarrow0123,\quad 0001\leftrightarrow0012,\quad
      0010\leftrightarrow0112,\quad 0011\circlearrowleft,\quad
      0100\leftrightarrow0122,\\
      0101\leftrightarrow0120,\quad 0110\leftrightarrow0121,\quad 0111\circlearrowleft.
    \end{gathered}
  \]
  \Cref{fig:omega3} shows the orbits of $\Omega_3$. The map $\Omega_5$ has $2$ fixed points, $18$ orbits of size two and the orbit of
  size four given in the introduction. It exchanges the paths $01120$ and
  $01201$, which have $\area=\dinv=4$. The involution $I_5$ of
  \Cref{rmk:involution} has $4$ fixed points and $19$ orbits of size two. For
  instance $\Omega_5(00110)=01122$ takes $22$ hook moves, and the number of letters
  $0$ changes from $3$ to $1$. The walk computing $\Omega_5(00000)=01234$ makes
  $1{,}788$ hook moves.
\end{exam}

\begin{exam}\label{ex:three}
  We have $\Omega_3(010)=011$. The two words have height data
  $(2,1;10,\varnothing)$ and $(1,2;11,0)$, and $(\area,\dinv)$ equal to $(1,2)$
  and $(2,1)$. The walk makes two
  hook moves. All three hook labels have shape $(2,1)$, boundary label
  $(1,1;0,0)$ and weight $qt^2$. The lift $\phi(\theta)$ has the counter pair
  $(1,0)$ at the cell $(2,1)$ and no other nonzero entry. After one move the
  label is negative: the binomial at $(2,1)$ is selected and all counters are
  zero. The last label has the counter pair $(1,0)$ at the cell $(1,2)$. Since
  the base is $T_{(2,1)}=qt$ and $U_{(1,2)}=U_{(2,1)}=w_{(2,1)}=t$, the signs and
  weights can be read off directly.
\end{exam}

\begin{exam}\label{ex:seven}
  $\Omega_7(0001221)=0101122$. The height data and statistics are
  \[
    \begin{array}{ccccc}
      \toprule
      \gamma&\alpha&(\pi_h)&\area&\dinv\\\midrule
      0001221&(3,2,2)&(0011,110,0)&6&7\\
      0101122&(2,3,2)&(1011,0011,0)&7&6\\\bottomrule
    \end{array}
  \]
  The walk makes $58$ hook moves. All hook labels below have boundary label
  $(1,1;0,0)$ and weight $q^6t^7$. The following table lists the labels after
  $0$, $1$, $2$, $3$, $4$ and $58$ hook moves.
  \[
    \begin{array}{ccccl}
      \toprule
      \text{moves}&\text{sign}&\text{shape}&\text{selected}&\text{counter pairs}\\\midrule
      0&+&(3,3,1)&(2,2)&((0,0),(0,0),(0,0),(0,0),(0,0),(0,0),(0,0))\\
      1&-&(4,2,1)&(2,2)&((0,0),(1,0),(0,0),(0,0),(0,0),(0,0),(0,0))\\
      2&+&(4,2,1)&-&((0,0),(1,0),(0,0),(0,0),(0,0),(0,0),(1,1))\\
      3&-&(4,2,1)&(2,1)&((0,0),(1,0),(0,0),(0,0),(0,0),(0,0),(0,1))\\
      4&+&(4,2,1)&-&((0,0),(1,0),(0,0),(1,0),(0,0),(0,0),(0,1))\\
      58&+&(4,2,1)&-&((0,0),(1,0),(1,0),(0,2),(0,0),(0,0),(0,0))\\\bottomrule
    \end{array}
  \]
  The walk of $\Omega'_7$ from $0101122$ visits the same labels in reverse
  order (see the proof of \Cref{prop:Omegan}).
\end{exam}

\begin{exam}\label{ex:eight}
  This example shows the inverse walk. For $\gamma=00012340$ we have
  $\Omega_8^{-1}(\gamma)=\Omega'_8(\gamma)=00101230$, with
  \[
    \begin{array}{ccccc}
      \toprule
      \gamma&\alpha&(\pi_h)&\area&\dinv\\\midrule
      00012340&(4,1,1,1,1)&(0010,1,1,1,\varnothing)&10&7\\
      00101230&(4,2,1,1)&(01010,01,1,\varnothing)&7&10\\\bottomrule
    \end{array}
  \]
  The walk of $\Omega'_8$ makes $408$ hook moves. Its hook labels in $\cW_8(q,t;x)$
  have weight $q^7t^{10}$. The first and the last have shape $(4,3,1)$, boundary
  label $(1,1;0,0)$ and no selected binomial. Their counter pairs are
  \[
    \begin{gathered}
      ((0,0),(1,0),(0,0),(3,0),(0,0),(0,0),(0,0),(0,0)),\\
      ((0,0),(0,0),(0,2),(0,0),(3,0),(0,0),(0,0),(1,0)).
    \end{gathered}
  \]
  On the other hand $\Omega_8(\gamma)=00123001\ne \Omega_8^{-1}(\gamma)$.
\end{exam}

\begin{exam}\label{ex:counters}
  Let $\theta$ be the path label with the height data of $0012$ and the
  counters $k_{0,1}=k_{2,0}=1$, and let $\theta'$ be the path label with the
  height data of $0001$ and the counters $k_{0,2}=k_{1,0}=1$, all other counters
  being zero. Then $(\area,\dinv)$ is $(5,2)$ for $\theta$ and $(2,5)$ for
  $\theta'$, and $\Omega'_4(\theta)=\theta'$. The walk makes $22$ hook moves, and the
  walk of $\Omega_4$ from $\theta'$ visits the same hook labels in reverse order.
  Under the bijection $\chi$ of \Cref{cor:valleys}, $\theta$ and $\theta'$
  correspond to the pairs $(001220,\{5,6\})$ and $(001100,\{4,6\})$,
  which have $2$ and $3$ letters $0$ that are not zero valleys. Thus $\chi^{-1}\circ\Omega_4\circ\chi$ sends
  $(001100,\{4,6\})$ to $(001220,\{5,6\})$ and does not preserve the number
  of letters $0$ that are not zero valleys.
\end{exam}

\section*{Declaration of AI use}
The authors used AI tools to compute examples, to develop ideas further and
to assist with the writing. The authors take full responsibility for the
content of this paper.

\bibliographystyle{amsalpha}
\bibliography{references}

\end{document}